\documentclass[a4paper,12pt,twoside]{amsart}
\usepackage{xurl} 
\usepackage[english]{babel}
\usepackage[T1]{fontenc}
\usepackage{lmodern,microtype,amsmath,amssymb,amsthm}
\usepackage{graphicx,xcolor,geometry,fancyhdr,xurl}
\usepackage{tikz}
\usepackage{lipsum}
\usepackage[hidelinks]{hyperref}
\usepackage{lastpage}
\definecolor{JournalInk}{HTML}{183A3A}
\numberwithin{equation}{section}
\newtheorem{theorem}{Theorem}[section]
\newtheorem{lemma}[theorem]{Lemma}
\newtheorem{proposition}[theorem]{Proposition}
\newtheorem{corollary}[theorem]{Corollary}
\theoremstyle{definition}
\newtheorem{definition}[theorem]{Definition}
\theoremstyle{remark}
\newtheorem{remark}[theorem]{Remark}

\numberwithin{equation}{section}
\makeatletter
\newtheorem{thmx}{\normalfont\textbf{Theorem}}

\newcommand{\beq}{\begin{equation}}
\newcommand{\eeq}{\end{equation}}

\newcommand{\ba}{\begin{array}}
\newcommand{\ea}{\end{array}}
\newcommand{\bt}{\begin{theorem}}
\newcommand{\et}{\end{theorem}}
\newcommand{\bp}{\begin{proposition}}
\newcommand{\ep}{\end{proposition}}
\newcommand{\bl}{\begin{lemma}}
\newcommand{\el}{\end{lemma}}
\newcommand{\bc}{\begin{corollary}}
\newcommand{\ec}{\end{corollary}}
\newcommand{\bi}{\begin{itemize}}
\newcommand{\ei}{\end{itemize}}
\newcommand{\ben}{\begin{enumerate}}
\newcommand{\een}{\end{enumerate}}
\newcommand{\bpf}{\begin{proof}}
\newcommand{\epf}{\end{proof}}
\newcommand{\bpff}{\begin{proofof}}
\newcommand{\epff}{\end{proofof}}
\newcommand{\bdf}{\begin{definition}\rm}
\newcommand{\edf}{\end{definition}}
\newcommand{\br}{\begin{remark}\rm}
\newcommand{\er}{\end{remark}}
\newcommand{\bex}{\begin{example}\rm}
\newcommand{\eex}{\end{example}}
\def\qu#1{{[\![\, #1\, ]\!]}}
\def\pri{\hbox to 10pt{\hfil\hbox to 0.4pt{\vrule height5pt width0.4pt
                 depth0pt}\vrule width5pt height0.4pt depth0pt\hfil}}
\catcode`\@=11
\newdimen\cdsep
\def\cdstrut{\vrule height .3\cdsep width 0pt depth .2\cdsep}
\def\@cdstrut{{\advance\cdsep by 2em\cdstrut}}

\def\arrow#1#2{
  \ifx d#1
    \llap{$\scriptstyle#2$}\left\downarrow\cdstrut\right.\@cdstrut\fi
  \ifx u#1
    \llap{$\scriptstyle#2$}\left\uparrow\cdstrut\right.\@cdstrut\fi
  \ifx r#1
    \mathop{\hbox to \cdsep{\rightarrowfill}}\limits^{#2}\fi
  \ifx l#1
    \mathop{\hbox to \cdsep{\leftarrowfill}}\limits^{#2}\fi
}
\catcode`\@=12

\newcommand{\E}{{\bf D}}

\newcommand{\gM}{{\bf M}}
\newcommand{\gG}{{\bf G}}

\newcommand{\gp}{{2}}

\newcommand{\GG}{{\bf G}}

\newcommand{\B}{{\mathcal B}}
\newcommand{\R}{{\mathcal R}}
\newcommand{\Z}{{\mathcal Z}}

\newcommand{\gR}{{\mathbb R}}

\newcommand{\gZ}{{\mathbb Z}}

\newcommand{\Rn}{{\mathbb R}^{n}}
\newcommand{\RN}{{\mathbb R}^{N}}
\newcommand{\Rm}{{\mathbb R}^{m}}

\newcommand{\RnN}{{\mathbb R}^{n+N}}

\newcommand{\calS}{{\mathcal S}}

\newcommand{\A}{{\mathcal A}}
\newcommand{\D}{{\mathcal D}}
\newcommand{\F}{{\mathcal F}}
\newcommand{\G}{{\mathcal G}}
\newcommand{\calL}{{\mathcal L}}

\newcommand{\M}{{\mathcal M}}
\newcommand{\N}{{\mathcal N}}
\newcommand{\Ha}{{\mathcal H}}

\newcommand{\rP}{\mathop{\mathbb{P}}\nolimits}

\def\det{\mathop{\rm det}\nolimits}

\def\sgn{\mathop{\rm sgn}\nolimits}

\def\cof{\mathop{\rm cof}\nolimits}

\def\adj{\mathop{\rm adj}\nolimits}

\newcommand{\tr}{\mbox{\rm tr}}
\newcommand{\vol}{\mbox{\rm vol}}

\newcommand{\Sph}{{\mathbb S}}

\newcommand{\wdgc}{\wdg\cdots\wdg}

\let\a=\alpha
\let\be=\beta
\let\c=\chi
\let\d=\delta
\let\e=\varepsilon
\let\f=\phi

\let\g=\gamma
\let\k=\kappa
\let\l=\lambda
\let\m=\mu
\let\n=\nu
\let\o=\omega
\let\p=\pi
\let\q=\psi
\let\r=\rho
\let\s=\sigma
\let\t=\theta
\let\tt=\tau
\let\x=\xi
\let\y=\eta
\let\z=\zeta

\let\DD=\Delta
\let\LL=\Lambda
\let\SS=\Sigma
\let\O=\Omega

\let\GG=\Gamma

\let\wih=\widehat
\let\wdg=\wedge

\let\wid=\widetilde

\let\pa=\partial
\let\sb=\subset

\let\fa=\forall
\let\tim=\times

\let\ol=\overline

\let\ds=\displaystyle

\let\lan=\langle
\let\ran=\rangle

\let\i=\infty
\let\lm=\limits

\def\dd{{d}}

\newcommand{\SPd}{{{\mathbb S}^{\gp}}}

\newcommand{\ArticleTitle}{On the relaxed Dirichlet energy of maps from Finsler manifolds}
\newcommand{\ShortTitle}{Dirichlet energy of maps from Finsler manifolds}
\newcommand{\ShortAuthors}{D. Mucci and L. Nicolodi}
\newcommand{\Keywords}{Finsler manifolds, Sobolev mappings, relaxed energy, currents}
\newcommand{\MSC}{53B40, 49Q15, 28A75, 49J52}

\newcommand{\Author}[3]{%
  \begin{minipage}[t]{.47\linewidth}\raggedright
    \strut\textbf{#1}\par\small #2\par\footnotesize\nolinkurl{#3}
    \smallskip
  \end{minipage}\hspace{.05\linewidth}\ignorespaces}

\newcommand{\Authors}{%
  \Author{Domenico Mucci}{
Dipartimento di Scienze Fisiche, Informatiche e Matematiche,
Universit\`{a} degli Studi di Modena e Reggio Emilia, 
via G. Campi 213/B, I-41125
Modena, Italy}{domenico.mucci@unimore.it}
  \Author{Lorenzo Nicolodi}{
Dipartimento di Scienze Matematiche, Fisiche e Informatiche,
Universit\`{a} degli Studi di Parma, 
Parco Area delle Scienze 53/A, I-43124
Parma, Italy}{lorenzo.nicolodi@unipr.it}}

\hypersetup{pdftitle={\ArticleTitle},pdfauthor={Domenico Mucci and Lorenzo Nicolodi}}

\newcommand{\JournalDetails}{%
  \footnotesize\raggedright
  {\color{JournalInk}\bfseries Vol.\ 1 (2027),\par}
  \smallskip{\bfseries Paper 6, \pageref{LastPage} pp.\ \par}
  \smallskip
  \textbf{DOI}\enspace
  \href{https://doi.org/10.15781/cb1rhx45}{\nolinkurl{10.15781/cb1rhx45}}\par
  }
\newcommand{\ArticleNote}{\bigskip
   \noindent\textcopyright\ 2026 Authors. Licensed under
\href{https://creativecommons.org/licenses/by/4.0/}{CC BY 4.0}.\par
}

\renewcommand{\maketitle}{%
  \thispagestyle{plain}%
  \noindent\begin{minipage}[c]{.31\linewidth}
    \JournalDetails
  \end{minipage}%
  \begin{minipage}[c]{.38\linewidth}\centering
    {\scshape\color{JournalInk}\fontsize{25}{29}\selectfont Analitiko\par}
  \end{minipage}%
  \begin{minipage}[c]{.31\linewidth}\raggedleft
    \includegraphics[height=33mm]{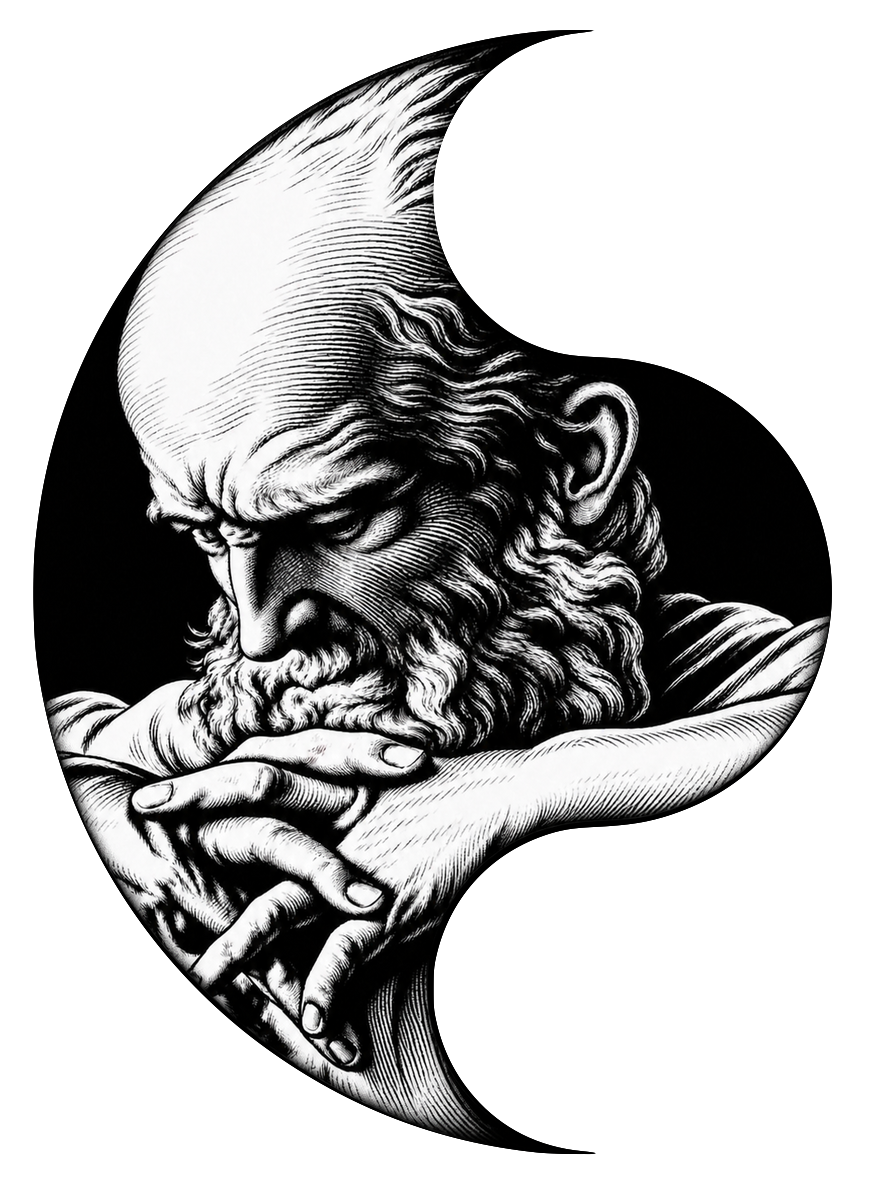}
  \end{minipage}\par
  \vspace{2.5mm}{\color{JournalInk}\hrule height .75pt}\vspace{6mm}%
  {\raggedright\color{JournalInk}\bfseries\fontsize{27}{31}\selectfont\ArticleTitle\par}%
  \vspace{8mm}
  {\raggedright\noindent\Authors\par}{\small\ArticleNote}%
  \vspace{4mm}}
\renewenvironment{abstract}{%
  \par\hrule height .4pt\smallskip
  \small\noindent\textbf{Abstract.}\enspace\ignorespaces
}{%
  \par\smallskip\noindent\textbf{Keywords.}\enspace\Keywords\par
  \smallskip\noindent\textbf{MSC 2020.}\enspace\MSC\par
  \smallskip\hrule height .4pt\par}

\begin{document}
\maketitle

\begin{abstract}
The Dirichlet energy of Sobolev maps from Finsler to Riemannian manifolds is studied.
In particular, the relaxed energy and its implications for maps with values in the 2-sphere are discussed.
In dimension two, the least local energy cost of a degree-one bubble is computed.
\end{abstract}

\section{Introduction}

\subsection{Background and overview}

The classical Dirichlet energy measures the size of the differential of a map between geometric spaces by integrating its squared norm.
For maps from a Euclidean domain into a Euclidean space,
it is given by the integral of the squared gradient, with a conventional factor of $1/2$. 
The definition extends naturally to maps between Riemannian manifolds, whose metrics determine the pointwise norm of the 
differential and the volume measure on the domain. Critical points of this energy are called harmonic maps, which play 
an important role in differential geometry, analysis, and mathematical physics, including the study of minimal surfaces and models 
of liquid crystals (cf. \cite{DHS,EL,GMSl-2,JOST84,MuNi12,MuNi16}).

In the calculus of variations, one frequently works with Sobolev maps, which need not be smooth and may possess topological
singularities that obstruct strong approximation in $W^{1,2}$ by smooth maps into the same target manifold.
Even when smooth approximation is possible in $L^2$, 
the approximating sequences may carry an unavoidable excess of Dirichlet energy that is lost upon passage to the limit.
The \textit{relaxed Dirichlet energy} captures this energy cost by taking the infimum of the $\liminf$ of the Dirichlet energies over 
all smooth sequences converging to the prescribed map in $L^2$.
In the Riemannian setting, for domains of dimension $n\ge3$ and target the unit sphere $\Sph^2$, 
the difference between the relaxed and original Dirichlet energies admits a geometric characterization 
in terms of minimal connections, under the hypotheses recalled 
below (cf. \cite{GMM2008}). This difference equals $4\pi$ times the least Riemannian mass of an integer-multiplicity rectifiable 
$(n-2)$-current whose boundary, relative to the domain, is the distributional singularity current of the map, with 
connections to the boundary of the domain allowed.

A natural generalization is to replace the Riemannian domain with a \textit{Finsler manifold}. 
Unlike Riemannian geometry, where lengths are induced by inner products varying smoothly from point to point, 
Finsler geometry allows more general, possibly non-reversible norms on tangent spaces, 
so that a vector and its opposite may have different lengths.
This directional anisotropy makes Finsler manifolds well suited for modeling media where 
propagation speed or resistance depends on direction (cf. \cite{BCSbook}).

The aim of this paper is to connect Finsler geometry with geometric measure theory in the study of the Dirichlet energy 
and its relaxation for Sobolev maps from Finsler manifolds into Riemannian manifolds,
with particular emphasis on maps taking values in the unit sphere $\Sph^2$. 
The main contributions can be summarized as follows. 
In dimensions $n\ge3$, we identify a canonical Riemannian metric whose Dirichlet energy agrees with the given Finsler Dirichlet energy. 
This identification allows us to apply the existing Riemannian relaxation theory to obtain an explicit energy-gap 
formula for $\Sph^2$-valued maps in terms of minimal connections. 
In dimension two, we determine the least local energy cost of a degree-one bubble. We also illustrate an extension of the 
averaged matrix construction to the $\ell^q$ norm on $\mathbb R^3$, with $q>2$, through its cofactor formulation.

\subsection{Analytical and geometric setting}

In this paper, we investigate the {\em Dirichlet energy} of Sobolev maps 
from a smooth, oriented Finsler manifold $(M,F)$ of dimension $n\geq 2$ to a smooth compact
Riemannian manifold $(\mathcal{N},h)$ of dimension $m\geq 2$ and without boundary.
%

\vskip0.1cm
A Finsler manifold $(M,F)$ is a smooth manifold $M$ equipped with a family of Minkowski norms $F(x,\cdot)$,
$x\in M$, which varies smoothly over the {slit} tangent bundle {$TM\setminus 0:=\{(x,y)\in TM \mid y\neq 0\}$} of $M$. 
On $TM\setminus{0}$,
the fundamental tensor $g_{ij}(x,y): = \frac12 \frac{\partial^2 F^2}{\partial y^i \partial y^j}(x,y)$ associated
to the Finsler structure $F$ defines a Riemannian metric $G$, the so-called Sasaki metric (cf. Section \ref{Sec:prelim} 
for a brief review on Finsler geometry).
%
Following \cite{Mo,vdM-W2009}, the (Dirichlet) energy of a smooth map $\phi: (M,F) \to ({\N},h)$ is given by
\begin{equation}\label{FR-energy}
  E_F(\phi) : = {\frac{1}{\a_{n-1} } } \int_{SM} e_F(\phi) dV_{SM},
  \end{equation}
where $dV_{SM}$ is the volume element of the Riemannian metric $G_{SM}$ induced on the (projective) sphere bundle 
$SM \subset TM\setminus{0}$ by the Sasaki metric $G$ on $TM\setminus{0}$,
$\a_{n-1}$ is the measure of the unit $(n-1)$-sphere $S^{n-1}$, and
$e_F(\phi) : SM \to [0, +\infty)$
 is the \textit{energy density} of $\phi$, defined by
\[
  e_F(\phi)(x,[y]) : = \frac 12 \sum_{j=1}^n h(\phi_*(e_j), \phi_*(e_j)),
   \]
where $\{e_j\}$ is an orthonormal basis with respect to the fundamental tensor $g$ at $(x,[y])\in SM$.
%
In local coordinates, the energy
takes the form
\[E_F(\phi, \O^n) =
{\frac{1}{\a_{n-1} } \int_{\O^n} \frac 12 }
\left( S^{ij} (x)\right) \frac{\partial \phi^\alpha}{\partial x^i} \frac{\partial \phi^\beta}{\partial x^j} h_{\alpha\beta}(\phi) dx,
   \]
where
\[
  S^{ij} (x) :=  \int_{S^{n-1}}  g^{ij}(x,y)   \frac{\det (g_{ij}(x,y))}{F(x,y)^n} d\sigma {(y)}
   \]
{and $(g^{ij}):=(g_{ij})^{-1}$.}
Here $(\O, \varphi= (x^1,\dots, x^n))$ and $(V, \psi=(u^1,\dots, u^m))$ are local charts of $M$ and ${\N}$, respectively,
such that $\phi(\O)\subset V$, $\varphi(\O) =:\O^n$ is an open set in $\Rn$, $\phi^\alpha = u^\alpha\circ \phi\circ\varphi^{-1}$,
$h_{\alpha\beta}$ are the components of the Riemannian metric $h$ with respect to $(u^\alpha)$, $\alpha, \beta=1,\dots,m$, 
and $d\sigma$
denotes the volume form of $S^{n-1}$.
This expression extends the classical Dirichlet energy for maps between Euclidean spaces
$\Rn$ and $\Rm$ and the Dirichlet energy for maps between Riemannian manifolds 
(cf. \cite{GMSl-2}), whose relaxed energy has been analyzed in \cite{GMM2008}.

\vskip0.1cm
By Nash's isometric embedding theorem, we identify $(\mathcal N,h)$ with an isometrically embedded submanifold 
of $\mathbb R^N$. Writing maps into $\mathcal N$ in ambient Euclidean components, the target inner product is the restriction of 
the Euclidean inner product. Consequently, contractions of their derivatives may be written using the Kronecker symbol $\delta_{ij}$.
For every local chart $(\O, \varphi)$ of $M$, we consider maps $u = \phi \circ \varphi^{-1}:\O^n\to\RN$, {where 
$\O^n=\varphi(\O)$ is an open set in $\Rn$.}
{Throughout the local analysis, we choose a coordinate chart $(U,\varphi)$ and an open set $\Omega$ with 
compact closure contained in $U$, and set $\Omega^n=\varphi(\Omega)$ to guarantee the validity of uniform ellipticity bounds 
and energy comparison (cf. Section \ref{ss:loc-bounds}).}

\vskip0.1cm
Denoting by $g(x,y)=(g_{\a\be}(x,y))$ the fundamental tensor of the Finsler structure, and writing $u=(u^1,\ldots,u^N)$, we have
\[
E_F(u,\O^n)=\frac 1{\a_{n-1}}\int_{\O^n}\frac 1 2
\left(\int_{S^{n-1}} \left(g^{\a \be}(x,y)\pa_\a  u^i(x)\pa_\be u^j(x)\d_{ij}\right)
\frac{\det g(x,y)}{F(x,y)^n}\,d\s(y) \right)\,dx\,,
\]
where summation over repeated indices $\a,\be=1,\ldots,n$ and $i,j=1,\ldots,N$ is adopted.
\par 
For ${\mathcal F}=C^\infty,\,L^2,\,W^{1,2}$ we deal with maps in the classes
\[
{\mathcal F}(\O^n,\N):=\left\{ u\in {\mathcal F}(\O^n,\RN)\mid u(x)\in\N\quad {\text{for $\calL^n$-a.e. $x\in\O^n$}} \right\} \,,
\]
where $\calL^n$ is the Lebesgue measure in $\Rn$.

Following Lebesgue--Serrin's approach, the {\textit{relaxed energy}} is defined for any map $u\in L^2(\O^n,\N)$ by
\[
\ba{rcl}
\wid E_{F}(u,\O^n):=  \inf \Bigl\{\liminf\lm_{k\to\i}
E_{F}(u_k,\O^n) & \mid & \{u_k\}\sb C^\i({\O^n},\N)\,, \\
&& u_k\to
u\,\,{\text{strongly in}}\,\, L^{2}(\O^n,\RN) \Bigr\}\,.
\ea
\]
{If $u$ has finite relaxed energy, then {$u\in W^{1,2}(\O^n,\N)$}.
For the target $\mathcal N=\mathbb S^2$,\footnote{Unlike the previously
used symbol $S^\gp$, the unit sphere as a target manifold will be denoted by $\Sph^\gp$.}
 the relaxation theorem recalled below also gives the converse.}
Furthermore, in
{dimension $n = 2$,} we have
$$ \wid E_{F}(u,\O^2) = E_{F}(u,\O^2)\quad\forall u\in W^{1,2}(\O^2,\N)\,. $$
If the target manifold $\N$ is the $\gp$-dimensional unit sphere $\Sph^\gp$
and the Finsler structure is Riemannian, the explicit formula of the relaxed energy has been computed in \cite{GMM2008}, 
see also \cite{Mu25}.

\subsection{Description of results and organization of the paper}

The purpose of this paper is to extend the relaxation results of \cite{GMM2008,Mu25} to the case of a general Finsler structure 
and to investigate the bubbling phenomenon in the critical dimension two. Our first main result shows that in any dimension 
$n\geq 3$, the Finsler Dirichlet energy coincides with the standard Dirichlet energy associated to a canonically induced 
Riemannian metric on $M$. Let $\calS^{n\tim n}_+$ denote the space of positive definite symmetric $n\times n$ matrices.

\medskip 
\noindent\textbf{Theorem \ref{T-tensor}} 
\emph{Let $(M,F)$ be a smooth Finsler manifold of dimension $n\geq 3$, and let $(\O,\varphi)$, with $\varphi(\O)=:\O^n\subset\Rn$, 
be a local chart.
\begin{enumerate}
\item There exists a smooth matrix-valued map $g[n]:\O^n\to\calS^{n\tim n}_+$ such that, 
{for every smooth map $u:\Omega^n\to\N$,}
the Finsler energy of $u$ 
coincides with its Dirichlet energy on the Riemannian manifold $(\O^n,g[n])$, namely
\begin{equation}\label{energy-id}
 E_F(u,\O^n)=E_{g[n]}(u,\O^n):=\frac 12\int_{\O^n}\left(g[n]^{\a\be}(x)\,\pa_\a u^i(x)\,\pa_\be u^j(x)\,\d_{ij}\right)\sqrt{\det g[n](x)}\,dx\,.
  \end{equation}
Explicitly, $g[n]$ is given by
\begin{equation}\label{g-n-intro}
g[n](x):=(\det A_n(x))^{1/(n-2)}A_n(x)^{-1}\,,\qquad n\geq 3\,,
\end{equation}
where $A_n(x)=(A_n^{\a\be}(x))\in\calS^{n\tim n}_+$ has entries
\begin{equation}\label{Ap-int}
A_n^{\a\be}(x):=\frac 1{\a_{n-1}}\int_{S^{n-1}} g^{\a\be}(x,y)\,\frac{\det g(x,y)}{F(x,y)^n}\,d\s(y)\,.
\end{equation}
\item The local matrices $g[n]$ are the coordinate representations of a globally defined smooth Riemannian metric on $M$, 
so the identity $E_F(u)=E_{g[n]}(u)$ holds globally on $M$ for every smooth map $u:M\to\N$.
\end{enumerate}}

\br
Under the local bounds established in Section~\ref{ss:loc-bounds},
the identity \eqref{energy-id} also holds for every
$u\in W^{1,2}(\O^n,\mathcal N)$. Indeed, the algebraic identity
$\sqrt{\det g[n]}\,g[n]^{-1}=A_n$ yields
\[
\frac12\sqrt{\det g[n]}
\sum_{a,b=1}^n g[n]^{ab}
\big\langle \partial_a u,\partial_b u\big\rangle_{\mathcal N}
=
 \frac12\sum_{a,b=1}^n A_n^{ab}
  \big\langle \partial_a u,\partial_b u\big\rangle_{\mathcal N}
    \]
almost everywhere, where the target inner product is evaluated at $u(x)$. The local bounds ensure 
that these energy densities are integrable, and integration gives \eqref{energy-id}.
Here $\partial_a u$ denotes the weak derivative of $u$,
viewed as an $\mathbb R^N$-valued map through the chosen
isometric embedding of $\mathcal N$ into $\mathbb R^N$;
$\partial_a u$ lies in $T_{u(x)}\mathcal N$ for almost every $x$.
\er

\medskip
In the case $\N=\Sph^\gp$, Theorem \ref{T-tensor} enables us to apply the relaxation theory developed in \cite{GMM2008,Mu25} to obtain 
an explicit formula for the relaxed Finsler energy in all dimensions $n\geq 3$. To state it, recall that to every map 
$u\in W^{1,\gp}(\O^n,\Sph^\gp)$ one associates an $(n-3)$-dimensional current $\rP(u)$ capturing the topological singularities 
of $u$ (see \eqref{PuSd}). Given a Riemannian metric $g$ on $\O^n$, we denote by $m_{i,\O^n}^g(\rP(u))$ the minimal $g$-mass 
among all integer multiplicity rectifiable $(n-\gp)$-currents $\GG$ in $\O^n$ whose boundary satisfies $\pa\GG=\rP(u)$ (relative 
to $\O^n$, i.e., allowing connections to $\pa\O^n$; see \eqref{intm}). Our second main result is the following.

\medskip
\noindent\textbf{Theorem \ref{Finsler-gap}} 
\emph{Let $n\geq 3$ and $\N=\Sph^\gp$, and let $\O^n\subset\Rn$ be a bounded smooth coordinate domain satisfying the local 
ellipticity bounds of Section \ref{ss:loc-bounds}. Then for every $u\in L^\gp(\O^n,\Sph^\gp)$, we have $\wid E_F(u,\O^n)<\i$ if 
and only if $u\in W^{1,\gp}(\O^n,\Sph^\gp)$. Moreover, for every $u\in W^{1,\gp}(\O^n,\Sph^\gp)$, the Finsler energy gap is given by
\begin{equation}\label{gap}
  \wid E_F(u,\O^n)-E_F(u,\O^n)=\Ha^\gp(\Sph^\gp)\cdot m_{i,\O^n}^{g[n]}(\rP(u))<\i\,,
   \end{equation}
where $g[n]$ is the induced Riemannian metric defined in \eqref{g-n-intro}--\eqref{Ap-int}.}

\medskip
For instance, if $n=3$ and $\O^3=B^3$, the unit ball centered at the origin, for the vortex map $u_V(x)=x/|x|$, the $0$-current 
$\rP(u_V)$ agrees up to sign with the Dirac measure at the origin, and hence $m_{i,B^3}^{g[3]}(\rP(u_V))$ equals the minimal 
value of the $g[3]$-length $\int_0^L |\g'(s)|_{g[3](\g(s))}\,ds$ over all rectifiable curves $\g$ in $B^3$ connecting the origin to a 
point on the boundary of $B^3$. In addition, in Section \ref{sss:extension} we show that the construction of the averaged coefficient 
matrix \eqref{Ap-int} defining the quadratic energy can also be extended beyond the strictly elliptic Finsler setting; specifically, 
we treat the 
{$\ell^q$-norm}
$\Vert y\Vert_q:=\left(|y_1|^q+|y_2|^q+|y_3|^q\right)^{1/q}$ on $\gR^3$ with $q>2$, despite the degeneracy 
of its fundamental tensor along coordinate planes.
{Finally, in the critical dimension $n=2$, the relaxed energy
coincides with the original Dirichlet energy. We nevertheless
investigate the least local energy cost of a degree-one
spherical bubble concentrated at a prescribed point.}
Fix $x_0\in\O^2$ and $q\in\Sph^2$, and for $r>0$ small enough so that $\overline{B_r(x_0)}\subset\O^2$, 
define the minimal local degree-one energy cost
\[
\beta_r(x_0):=\inf\left\{ E_F(u,B_r(x_0)) \;\middle|\; u\in C^\i(\overline{B_r(x_0)},\Sph^2),\; u=q\text{ near }\pa B_r(x_0),\; \deg u=1 \right\} .
\]

\medskip
\noindent\textbf{Theorem \ref{Tcritexp}} 
\emph{Under the above hypotheses, the limit $\beta(x_0):=\lim_{r\to 0}\beta_r(x_0)$ exists, is independent of $q\in\Sph^2$, and satisfies
\[
\beta(x_0)=\Ha^2(\Sph^2)\sqrt{\det A_2(x_0)}\,,
\]
where $A_2(x_0)$ is the $2\times 2$ averaged matrix given by \eqref{Ap-int} for $n=2$. In particular, if $F$ is Riemannian, then $\beta(x_0)=\Ha^2(\Sph^2)=4\pi$.}

\medskip
\noindent\textbf{Organization of the paper.} Section \ref{Sec:prelim} collects some known results from Finsler geometry, following the book \cite{BCSbook} and the papers \cite{vdM-W2006, vdM-W2009}. 
{Section \ref{Sec:energy} proves Theorem \ref{T-tensor} and establishes the local ellipticity bounds.}
Section \ref{Sec:rel} fixes notation and recalls the needed results on the relaxed energy in the Riemannian case 
from \cite{GMM2008} and \cite{Mu25}. Finally, Section \ref{Sec:results} discusses the relaxed energy in the Finsler case and proves Theorem \ref{Finsler-gap} 
by establishing the energy gap formula \eqref{gap}, examines the $g[n]$-mass of minimal connections and the 
{$\ell^q$-norm}
extension, and then addresses the bubbling phenomenon in dimension two, proving Theorem \ref{Tcritexp}. 

\vskip0.2cm
\noindent {\bf Acknowledgments}. 
Authors were partially supported by 
the GNAMPA of INdAM (D.M.); 
projects PRIN 2017 and 2022 ``Real and Complex 
Manifolds: Topology, Geometry and Holomorphic Dynamics",
and by the GNSAGA of INdAM (L.N.). 
The authors would like to thank the referee for his/her useful comments and suggestions.
%
%
\section{Preliminaries on Finsler geometry}
\label{Sec:prelim}

\subsection{Finsler manifolds}

Let $M$ be an $n$-dimensional oriented smooth manifold and let
$TM = \left\{ (x, y) \mid x\in M, \, y \in T_xM \right\}$ denote the tangent bundle of $M$
with natural projection $\pi :TM \to M$, $(x,y) \mapsto x$.
A local chart $\varphi : \Omega \to \Rn$ on an open subset $\Omega \subset M$ with
coordinate functions $(x^1,\dots, x^n)$ canonically defines a local chart $\psi: \pi^{-1}(\O) \to \varphi(\O) \times \Rn$
on $\pi^{-1}(\O)\subset TM$
with local coordinates $(x^1, \dots,x^n,y^1,\dots,y^n)$ given by
\[
 x^i (x,y) = x^i(x), \quad y^i(x,y) = y^i, \quad (x,y) \in \pi^{-1}(\O),
\]
where $y = y^i\frac{\partial}{\partial x^i}\in T_xM$.\footnote{We adopt Einstein's summation convention on repeated indices.}
The \textit{slit tangent bundle}
 $\pi_0 : TM \setminus 0 \to M$ is the sub-bundle of $TM$ consisting of all non-zero tangent vectors, i.e.,
$TM\setminus{0} := \left\{ (x, y) \in TM, \, y\neq 0 \right\}$ and $\pi_0$ is the restriction of $\pi$ to $TM\setminus{0}$.

\bdf\label{def-Finsler}
A \textit{Finsler structure} (or \textit{norm}) $F$ on $M$ is a function $F : TM \to [0,+\infty)$ such that:
\begin{enumerate}
\item (Regularity) $F \in C^\infty( TM\setminus{0})$;
\item (Homogeneity)
 $ F(x,ty) = tF(x,y), \, \forall\, (x,y) \in TM, \, t>0$;
\item (Ellipticity) the $n\times n$ Hessian matrix
\[
\left(g_{ij}(x,y) \right): =\left( \frac12 \frac{\partial^2 F^2}{\partial y^i \partial y^j}(x,y)\right)
= \left( \frac12\left( F^2\right)_{y^i y^j}(x,y)\right)
  \]
   is \textit{positive definite} at every $(x,y) \in TM\setminus{0}$.
\end{enumerate}
The pair $(M,F)$ is called a \textit{Finsler manifold}.
The properties (i)--(iii) of the Finsler structure imply that $F(x, \cdot) : T_xM \to [0,+ \infty)$ is a {\em Minkowski norm}
on each tangent space $T_xM$.
A Finsler structure $F$ induces a family of inner products $g^y$ on $T_xM$ by $g^y(u,w) = g_{ij}(x,y)u^iw^j$, where
$y = y^i \left.{\frac{\partial}{\partial x^i}}\right|_{x}$, $u = u^i \left.{\frac{\partial}{\partial x^i}}\right|_{x}$,
and $w = w^i \left.{\frac{\partial}{\partial x^i}}\right|_{x}$. In particular, homogeneity yields that
$g^y(y,y) = g_{ij}(x,y)y^iy^j= F^2(x,y)$, for $y\neq 0$.

A Finsler structure $F$ is called \textit{Riemannian} if $g_{ij}(x,y) = \bar g_{ij}(x)$ are independent of $y$.
Any Riemannian manifold $(M,\bar g)$ with metric $\bar g$ is a Finsler manifold with $F(x,y) : = \sqrt{\bar g_{ij}(x)y^iy^j}$.
\edf

\br
Euler's Theorem on homogeneous functions and the homogeneity condition (ii) imply
that
\begin{equation}\label{F-pos}
  F(x,y)>0, \, \forall\, (x,y) \in TM\setminus{0}.
   \end{equation}
\er

\subsection{The Riemannian vector bundle \texorpdfstring{${(\pi_0^*TM,g)}$}{(pi_0^*TM,g)}}

Let $\pi_0 : TM\setminus{0} \to M$, $\pi_0(x,y) = x$, be the slit tangent bundle and let $p: \pi_0^*TM \to TM\setminus 0$ denote
the pull-back of the tangent bundle $\pi : TM \to M$ by $\pi_0 : TM\setminus{0} \to M$. The total space $\pi_0^*TM$ is the
subset of $(TM\setminus 0) \times TM$ given by
\[
\begin{array}{rl}
\pi_0^*TM = & \left\{ (v,w) \in (TM\setminus 0) \times TM \mid \pi_0(v) = \pi (w)  \right\} \\
= &
\left\{ (v,w) \in (TM\setminus 0) \times TM \mid w\in T_{\pi_0(v)}M \right\}
\end{array}
\]
and the projection map $p: \pi_0^*TM \to TM\setminus 0$ is defined by $p(v,w) = v$. We have the commutative diagram
$$
\begin{matrix}
  \pi_0^*TM                   & \arrow{r}{\widehat{\pi}_0}   & TM                   \\
  \arrow{d}{p} &                      & \arrow{d}{\pi} \\
  TM\setminus 0                  & \arrow{r}{\pi_0} & M                  \\
\end{matrix}
$$
where, for $(v,w) \in \pi_0^*TM$, $\widehat{\pi}_0 (v,w) = w$. Moreover, $\widehat{\pi}_0$ carries each vector space $p^{-1}(v)$
isomorphically onto the vector space $\pi^{-1}(\pi_0(v))= T_{\pi_0(v)}M$, i.e., the fiber of $\pi_0^*TM$ at $(x,y)\in TM\setminus{0}$
is isomorphic to $T_x M$.
Analogously, we can consider the pull-back $\pi_0^* : T^*M \to TM\setminus{0}$ of the
cotangent bundle $T^*M\to M$. In this case,
the fiber at $(x,y)\in TM\setminus{0}$ is isomorphic to $T^*_x M$.

\vskip0.1cm
Let ${\partial_i}\vert_{v} := \left(v, \left.{\frac{\partial}{\partial x^i}}\right|_{x}\right)$, $v\in T_{x}M$, $i=1,\dots,n$, denote the natural local
basis for $\pi_0^*TM$. The Finsler structure defines two tensors $g$ and $A$ on $\pi_0^*TM$ by
\[
g({\partial_i}\vert_{v}, {\partial_j}\vert_{v}) = g_{ij}(x,y), \quad
A({\partial_i}\vert_{v}, {\partial_j}\vert_{v},{\partial_k}\vert_{v})= \frac{F}{2} \frac{\partial g_{ij}}{\partial y^k} (x,y)
= \frac{F}{4} (F^2)_{y^iy^jy^k},
\]
where $v = y^i \left.{\frac{\partial}{\partial x^i}}\right|_{x}$.
The tensors $g$ and $A$ are called the \textit{fundamental tensor} and the
\textit{Cartan tensor}, respectively.
They define global sections of the bundles
$\otimes^2 \pi_0^*T^*M$ and $\otimes^3 \pi_0^*T^*M$, respectively.
Moreover, $F$ is Riemannian if and only if $A\equiv 0$.

\vskip0.1cm
\textit{The fundamental tensor $g$ defines a Riemannian structure on the vector bundle
$p : \pi_0^*TM \to TM\setminus 0$.}

\br
It is common practice in Finsler geometry to use the same symbol $\frac{\partial}{\partial x^i}$ to denote three different objects: (1) a
coordinate vector field on $M$; (2) a coordinate vector field on the tangent bundle $TM$; and (3)
the natural section ${\partial_i}$ of $\pi_0^*TM$.  Analogous considerations can be made for the
symbols $dx^i$, $i=1,\dots,n$. Depending on the interpretation, they obey different
transformation rules under local coordinate changes.  The appropriate
meaning of $\frac{\partial}{\partial x^i}$ and $dx^i$ will be clear from the context (cf. \cite{BCSbook,vdM-W2009} for more details).
\er

Regarding $\frac{\partial}{\partial x^i}$ as natural sections of $\pi_0^*TM$, there is
a distinguished global section of $\pi_0^*TM$ defined by
\begin{equation}\label{unit-vect-l}
 \ell(x,y): = \ell^i(x,y) \frac{\partial}{\partial x^i} : = \frac{y^i}{F(x,y)}\frac{\partial}{\partial x^i}.
   \end{equation}
Analogously, regarding $dx^i$ as natural sections of $\pi_0^*T^*M$,
there is a distinguished global section of $\pi_0^*T^*M$, the \textit{Hilbert form}, defined by
\begin{equation}\label{Hilbert-1-form}
 \omega: = \omega_i(x,y) dx^i  : = \frac{\partial F}{\partial y^i}(x,y) dx^i.
   \end{equation}

\br
The homogeneity of $F$
yields $\omega(\ell) =1$, i.e., $\ell$ and $\omega$ are dual of each other, and
\begin{equation} \label{unit-1}
  g_{ij}(x,y)\ell^i\ell^j = 1,  \quad g^{ij}(x,y)\omega_i\omega_j = 1, \quad (g^{ij})
:= (g_{ij})^{-1}.
    \end{equation}
\er

\subsection{The Sasaki type metric on \texorpdfstring{${TM\setminus 0}$}{TM \textbackslash\ 0}}

The \textit{formal Christoffel symbols} are the functions on $TM\setminus 0$ defined by
\begin{equation}
 \gamma^i_{jk}
 =\frac12 g^{il} \left( \frac{\partial 
{g_{l j}}
}{\partial x^k} - \frac{\partial g_{jk}}{\partial x^l}+ \frac{\partial g_{kl}}{\partial x^j}   \right).
   \end{equation}
Next, consider the coefficient $N^i_j$ of a \textit{non-linear connection} on $TM\setminus{0}$ (\textit{Ehresmann connection}),
defined by
\begin{equation}
 \frac{1}{F} N^i_{j} : =  \gamma^i_{jk} \ell^k -A^i_{jk}\gamma^k_{rl} \ell^r \ell ^l.
   \end{equation}
Using the coefficients $N^i_j$, one can define the following local sections of $T(TM\setminus{0})$ and $T^*(TM\setminus{0})$:
\begin{equation}
\frac{\delta}{\delta x^i} : = \frac{\partial }{\partial x^i} - N^j_i \frac{\partial }{\partial y^j}, \quad
\delta y^i : = dy^i + N^i_j dx^j.
\end{equation}
It easily follows that $\left\{ \frac{\delta}{\delta x^i}, F\frac{\partial}{\partial y^i} \right\}$ and $\left\{ {dx^i}, \frac{\delta y^i}{F} \right\}$ are local bases
for the tangent and cotangent bundle of $TM\setminus{0}$, respectively, which are dual of each other. The reason for introducing such new bases
is that they transform nicely under local coordinate change.
In fact, if $\tilde{x}^p = \tilde{x}^p(x^1,\dots,x^n)$, $p = 1,\dots,n$, is a local coordinates change on $M$ and
$\tilde{y}^p = \frac{\partial \tilde{x}^p}{\partial {x}^i}y^i$ is the induced coordinate change on $TM$, then
 (cf. \cite{BCSbook,vdM-W2006})
\begin{eqnarray}
\frac{\delta}{\delta \tilde{x}^p} &=& \frac{\partial {x}^i}{\partial \tilde{x}^p}\frac{\delta}{\delta {x}^i}, \quad
\frac{\partial}{\partial \tilde{y}^p} = \frac{\partial {x}^i}{\partial \tilde{x}^p}\frac{\partial}{\partial {y}^i}, \label{transf-rules1}\\
d\tilde{x}^p &=& \frac{\partial \tilde{x}^p}{\partial {x}^i} dx^i, \quad
\delta\tilde{y}^p = \frac{\partial \tilde{x}^p}{\partial {x}^i} \delta y^i. \label{transf-rules2}
\end{eqnarray}

\noindent
An important consequence of \eqref{transf-rules1} and \eqref{transf-rules2} is that
\begin{equation}\label{Sasaki-me}
G : =  g_{ij}(x,y)dx^i \otimes dx^j + g_{ij}(x,y) \frac{\delta y^i}{F(x,y)} \otimes \frac{\delta y^j}{F(x,y)}
  \end{equation}
  defines a Riemannian metric on $TM\setminus{0}$, the so-called \textit{Sasaki (type) metric}.
Observe that $G$ induces a splitting of $T(TM\setminus{0})$ into \textit{horizontal subspaces} spanned by
$\left\{ \frac{\delta}{\delta x^i}\right\}$
and \textit{vertical subspaces} spanned by $\left\{F\frac{\partial}{\partial y^i} \right\}$, respectively.
One can also prove that $\frac{\delta F}{\delta x^i} =0$, i.e., $F$ is horizontally constant.

\vskip0.1cm
\subsubsection{The Sasaki metric in terms of a local $G$-orthonormal coframe}
Let $\{e_i \}_{i=1}^n$ be an oriented $g$-orthonormal local frame on the Riemannian vector bundle $\pi_0^*TM$,
with $e_n := \ell$ (cf. \eqref{unit-vect-l}), and let
$\{\omega^i \}_{i=1}^n$ be its dual frame on $\pi_0^*T^*M$, with $\omega^n := \omega$, the Hilbert form (cf. \eqref{Hilbert-1-form}).
Locally, we can write
\[
 e_i = u^j_i \frac{\partial}{\partial x^j}, \qquad \omega^i = v^i_jdx^j \quad (i=1,\dots,n)
  \]
  for smooth functions $u^j_i$ and $v^i_j$ defined on $TM\setminus 0$.
Since $e_n = \ell$ and $\omega^n = \omega$, we have
\[
  u^i_n = \ell^i = y^i/F, \quad v^n_i = F_{y^i}.
  \]
Moreover,
\[
 u^k_jv^i_k = \delta^i_j, \quad u^i_k v^k_j = \delta^i_j, \quad u^k_iu^m_j g_{km}(x,y) = \delta_{ij},
  \]
which implies that
\begin{equation}\label{vij-g}
 \det(v^i_j) = \sqrt{\det(g_{ij})(x,y)}.
  \end{equation}
Using the functions $u^j_i$ and $v^i_j$, we can write the $G$-orthonormal analogs $\{ \hat{e}_i, \hat{e}_{n+i}\}$, $\{\omega^i, \omega^{n+i}\}$
of the dual bases
$\left\{ \frac{\delta}{\delta x^i}, F\frac{\partial}{\partial y^i} \right\}$, $\left\{ {dx^i}, \frac{\delta y^i}{F} \right\}$ by setting
\begin{eqnarray}
  \hat{e}_i = u^k_i\frac{\delta}{\delta x^k}, \quad          \hat{e}_{n+i} = u^k_i F \frac{\partial}{\partial y^k} \quad (i=1,\dots,n),\label{ON-G}\\
   \omega^i = v^i_k dx^k, \quad \omega^{n+i} = v^i_k \frac{\delta y^k}{F} \quad (i=1,\dots,n). \label{ON-G-dual}
     \end{eqnarray}
With respect to these $G$-orthonormal frames, the Sasaki metric $G$ takes the form
\[
 G = \delta_{ij}\omega^i\otimes \omega^j + \delta_{ij} \omega^{n+i} \otimes \omega^{n+j}
  \]
  and its volume form on $TM\setminus{0}$ becomes
 \begin{equation}\label{dV-TM0}
    dV_{TM\setminus{0}} = \omega^1\wedge \cdots \wedge \omega^n \wedge \omega^{n+1} \wedge \cdots \wedge \omega^{2n}.
    \end{equation}

\subsection{The sphere bundle \texorpdfstring{${SM}$}{SM}}

The (projective) \textit{sphere bundle}
\[
 SM : = \left\{ (x,[y]) \mid (x,y) \in TM\setminus{0}  \right\}
  \]
is the bundle of all rays $(x,[y]) : = \left\{(x, ty) \mid t>0 \right\}$.
$SM$ can be identified with  the \textit{indicatrix bundle}
\[
 \mathcal{I} := \left\{ (x,y) \in TM\setminus{0}  \mid F(x,y) = 1 \right\}
 \]
by the diffeomorphism
\[
 i : SM \to \mathcal I, \quad i(x,[y]) : = \left( x, \frac{y}{F}\right).
  \]
$\mathcal{I}\subset TM\setminus{0}$ results in a $(2n-1)$-dimensional submanifold of $TM\setminus{0}$,
oriented by the globally defined unit normal
{vector field $\nu : = \frac{y^i}{F(x,y)}\frac{\partial}{\partial y^i}$ on $TM\setminus{0}$ (which coincides with $y^i\frac{\partial}{\partial y^i}$ along $\mathcal{I}$, since $F=1$ there)}.

We let $(SM\cong \mathcal{I}, G_{SM})$ denote the oriented $(2n-1)$-dimensional submanifold of $TM\setminus{0}$
with the Riemannian metric $G_{SM}$ induced on $SM$ by
the Sasaki metric $G$ of $TM\setminus{0}$. We let
$dV_{SM}$ denote the volume form of $(SM,G_{SM})$.

Since $\omega^{2n} = d(\log F)$,
$\omega^{2n}$ vanishes on $\mathcal{I}$, which implies that $\hat{e}_{2n}$ is normal to $\mathcal{I}$
and $\hat{e}_1, \dots, \hat{e}_{2n-1}$ are tangent to $\mathcal{I}$. In particular, $\hat{e}_{2n}$
coincides with the normal vector field 
{$\nu = \frac{y^i}{F(x,y)}\frac{\partial}{\partial y^i}$ (i.e., $\nu = y^i \frac{\partial}{\partial y^i}$ along $\mathcal{I}$)}.
Thus, if we specify the orientation of $\mathcal{I}$ by requiring that $\{\hat{e}_1, \dots, \hat{e}_{2n-1}\}$ is positively
oriented, we can write
\begin{equation}\label{dV-SM}
  dV_{SM} = \omega^1\wedge \cdots \wedge \omega^n \wedge \omega^{n+1} \wedge \cdots \wedge \omega^{2n-1}.
   \end{equation}
In other words,
\[
 dV_{SM} (X_1, \dots, X_{2n-1}) = dV_{TM\setminus{0}}(X_1, \dots, X_{2n-1}, \nu),
 \]
 for all vector fields $X_1, \dots, X_{2n-1}$ tangential to $SM\cong \mathcal{I} \subset TM\setminus{0}$.

 \subsection{The volume form of \texorpdfstring{${SM}$}{SM} in local coordinates}

 Let $\varphi: \O \to \Rn$ be a local chart of $M$ with coordinates $(x^1, \dots, x^n)= (x^i)$, $i=1,\dots,n$. Consider the
 parametrization of $\mathcal{I} \cong SM$ given by
 \[
  \Phi : \O \times S^{n-1} \to \mathcal{I} \subset TM\setminus{0}, \quad \Phi(x, s) = \left(x, \frac{y}{F(x,y)}\right),
    \]
 where $S^{n-1}$ is the unit sphere in $\Rn$ and $y = y(x,s) = y^i(s ){\frac{\partial}{\partial x^i}}_{|x}$, being $y^i$ the 
 Cartesian coordinates of $s\in S^{n-1}$, that is,
 $s = (y^1(s), \dots, y^n(s))$. Let $ (s^1, \dots, s^{n-1})=(s^a)$, $a=1,\dots, n-1$, be local coordinates on $S^{n-1}$. Then
 \begin{eqnarray}
 \Phi_* \left(\frac{\partial}{\partial x^i} \right) &=& \frac{\partial}{\partial x^i} - \frac{1}{F^2}\frac{\partial F}{\partial x^i} y^j \frac{\partial}{\partial y^j}
 \quad (i= 1,\dots,n) \label{dPhi-1}\\
  \Phi_* \left(\frac{\partial}{\partial s^a} \right) &=&
  \left(\frac{1}{F} \frac{\partial y^j}{\partial s^a} - \frac{1}{F^2} \frac{\partial F}{\partial y^k} \frac{\partial y^k}{\partial s^a} y^j \right)\frac{\partial }{\partial y^j}
 \quad (a= 1,\dots,n-1) {.} 
\label{dPhi-2}
 \end{eqnarray}
 Notice that, on the left-hand side, $\frac{\partial}{\partial x^i}$ denote tangent vectors to $\O$ with respect
 to the coordinates $(x^i)$ and $\frac{\partial}{\partial s^a}$ denote tangent vectors to $S^{n-1}$ with respect to the coordinates $(s^a)$,
 while, on the right-hand side,
 $\frac{\partial}{\partial x^i}$ and $\frac{\partial}{\partial y^i}$ denote tangent vectors to $TM$ with respect to the bundle coordinates
 $(x^i,y^i)$.
{We assume, without loss of generality, that the vectors 
$v_a : = (\frac{\partial y^1}{\partial s^a},\dots, \frac{\partial y^n}{\partial s^a})$ ($a=1, \dots n-1$) and
$v_n : = (y^1(s), \dots, y^n(s))$, which realize $\frac{\partial }{\partial s^a}$ and $s$ as vectors in $\mathbb{R}^n$, form
a positively oriented basis $[v_1,\dots,v_n]$ of $\Rn$.}
 Now, taking into account that the normal vector field to $\mathcal{I}$ at $\Phi(x,s) = \left(x, \frac{y(x,s)}{F(x,y(x,s))}\right)$ is given by
 \begin{equation}\label{nu-normal}
   \nu = \hat{e}_{2n}=  \frac{y^i}{F(x,y)} \frac{\partial}{\partial y^i},
    \end{equation}
combining \eqref{dPhi-1}, \eqref{dPhi-2}, and \eqref {nu-normal}, we have
\begin{eqnarray*}
&&dV_{TM\setminus{0}} \left( \Phi_* \left(\frac{\partial}{\partial x^1} \right), \dots,  \Phi_* \left(\frac{\partial}{\partial x^n} \right),
   \Phi_* \left(\frac{\partial}{\partial s^1} \right), \dots, \Phi_* \left(\frac{\partial}{\partial s^{n-1}} \right), \nu  \right) \\
    &&\quad =
 dV_{TM\setminus{0}} \left( \frac{\partial}{\partial x^1} , \dots,  \frac{\partial}{\partial x^n} ,
   \frac{1}{F} \frac{\partial y^j}{\partial s^1} \frac{\partial}{\partial y^j}, \dots, \frac{1}{F} \frac{\partial y^j}{\partial s^{n-1}} \frac{\partial}{\partial y^j}, \nu  \right).
        \end{eqnarray*}
On the other hand, since $F(\Phi(x,s))=1$, for all $x\in \O$ and $s\in S^{n-1}$, it follows from \eqref{vij-g}, \eqref{ON-G-dual}, and \eqref{dV-TM0}
that
\[
  {dV_{TM\setminus{0}}}_{|\Phi(x,s)} = \det (g_{ij}(x,y)) dx^1\wedge \cdots \wedge dx^n\wedge \delta y^1\wedge \cdots \wedge \delta y^n.
  \]
Accordingly, we compute
\[
\begin{array}{l}
\ds
dV_{TM\setminus{0}} \left( \Phi_* \left(\frac{\partial}{\partial x^1} \right), \dots,  \Phi_* \left(\frac{\partial}{\partial x^n} \right),
   \Phi_* \left(\frac{\partial}{\partial s^1} \right), \dots, \Phi_* \left(\frac{\partial}{\partial s^{n-1}} \right), \nu  \right) \\
\ds\qquad\qquad = +
    \frac{\det (g_{ij}(x,y))}{F(x,y)^n} \sqrt{\det{(\sigma_{ab})}},
 \end{array}  
\]
where
  $\sigma_{ab}:= \sum_{k=1}^n \frac{\partial y^k}{\partial s^a}\frac{\partial y^k}{\partial s^b}= {v_a\cdot v_b}$, $a,b = 1, \dots n-1$,
are the components, with respect to the local coordinates $(s^1,\dots, s^{n-1})$ on $S^{n-1}$, of the metric induced on $S^{n-1}$ by
the Euclidean metric on $\Rn$, i.e., the usual inner product ``$\cdot$''
of $\Rn$. {The sign in the volume formula above is due to the specific orientation of $\{v_1,\dots,v_n\}$}.
In particular, observe that
\[
 d\sigma: = \sqrt{\det{(\sigma_{ab})}} \,ds^1 \wedge \cdots \wedge ds^{n-1}
  \]
is the 
volume form of $S^{n-1}$ for the chosen orientation, so that with $B^n$ denoting the unit $n$-ball, and $\Ha^k$ the 
$k$-dimensional Hausdorff measure, we have
\[  
\int_{S^{n-1}}d \s=\a_{n-1}\,,\quad \a_{n-1}:=\Ha^{n-1}(S^{n-1})=n\,\calL^n(B^n)\,.
\]
Hence, we have
\[
\Phi^*dV_{SM} \left(\frac{\partial}{\partial x^1}, \dots, \frac{\partial}{\partial x^n}, \frac{\partial}{\partial s^1},
\dots, \frac{\partial}{\partial s^{n-1}}    \right) =  \frac{\det (g_{ij}(x,y))}{F(x,y)^n} \sqrt{\det{(\sigma_{ab})}},
 \]
which implies that on $\O\times S^{n-1}$
\begin{eqnarray}
 \Phi^*dV_{SM} 
  = \frac{\det (g_{ij}(x,y))}{F(x,y)^n} \, dx^1\wedge \cdots \wedge dx^n \wedge d\sigma.
     \end{eqnarray}

In conclusion, we can state the following.

 \begin{proposition}[cf. \cite{Mo,vdM-W2009}] \label{P-SM}
 Let $(M,F)$ be an $n$-dimensional Finsler manifold and let $\varphi : \O \to \Rn$ be a local chart with coordinates $(x^1,\dots, x^n)$.
 Let $f : SM \subset TM\setminus{0} \to \mathbb{R}$ be an integrable function with support in $\pi^{-1}(\O)$. Then,
 \[
 \int_{SM}{f(x,y) dV_{SM}} = \int_\O\left(\int_{S^{n-1}} f\Big(x, \frac{y}{F(x,y)}\Big)\frac{\det (g_{ij}(x,y))}{F(x,y)^n} d\sigma \right) dx.
 \]
In the above formula, $dx = dx^1 \wedge \cdots \wedge dx^n$ and $d\sigma$ denotes the 
volume form on $S^{n-1}$,
and $y = y(x,s)$ for $(x,s) \in \O \times S^{n-1}$ as defined above.
  \end{proposition}

\begin{corollary}
If the Finsler structure is Riemannian, i.e., $F^2 = \bar g_{ij}(x)y^iy^j$, and $f : M \to \mathbb{R}$ is an integrable function with support
in $\O$ and trivial extension to $SM$, then
\[
 \int_{SM}{f(x) dV_{SM}} =
{\a_{n-1}}
\int_\O{f(x) \sqrt{\det (\bar g_{ij}(x))} \, dx}=
{\a_{n-1}}
\int_M{f(x) dV_M}.
\]
     \end{corollary}
The corollary follows from the identity
\begin{equation}\label{Riem-case-formula}
  \int_{S^{n-1}}{\frac{\sqrt{\det (\bar g_{ij}(x))}}{(\bar g_{ij}(x)y^iy^j)^{n/2}}} d\sigma(y) =
{ \a_{n-1}\,, }
  \end{equation}
which holds for any positive definite symmetric matrix $(\bar g_{ij}(x))$. Here $y$ $=$ $(y^1,\dots,y^n)^\top$ is an
element of $S^{n-1}$. For a proof
of \eqref{Riem-case-formula}, we refer to \cite{vdM-W2006}.

\section{The energy functional of maps from Finsler manifolds}\label{Sec:energy}

According to Mo \cite{Mo} (cf. also \cite{vdM-W2009}) the \textit{energy density} of a smooth map $\phi: M \to {\N}$
from an $n$-dimensional Finsler manifold $(M,F)$ to an $m$-dimensional Riemannian manifold $({\N},h)$ is the
function $e_F(\phi) : SM \to [0, +\infty)$ defined by
\[
  e_F(\phi)(x,[y]) : = \frac12 \sum_{j=1}^n h(\phi_*(e_j), \phi_*(e_j)),
\]
where $\{e_j\}$ is a $g$-orthonormal basis at $(x,[y])\in SM$. In local coordinates, the energy density takes the form
\[
 e_F(\phi)(x,[y]) : = \frac12 g^{ij}(x,y) \frac{\partial \phi^\alpha}{\partial x^i} \frac{\partial \phi^\beta}{\partial x^j} h_{\alpha\beta}(\phi),
  \]
where $(\O, \varphi= (x^1,\dots, x^n))$ and $(V, \psi=(u^1,\dots, u^m))$ are local charts of $M$ and $\N$, respectively,
$\phi(\O)\subset V$, $\varphi(\O) =\O^n$ is an open set in $\Rn$, $\phi^\alpha = u^\alpha\circ \phi\circ\varphi^{-1}$, and
$h_{\alpha\beta}$ are the components of the Riemannian metric $h$ with respect to $(u^\alpha)$, $\alpha, \beta=1,\dots,m$.

The  \textit{energy} of the map $\phi: M \to {\N}$ is then given by
\[
  E_F(\phi) : =
{\frac{1}{\a_{n-1} } }
\int_{SM} e_F(\phi) dV_{SM},
  \]
where $dV_{SM}$ denotes the volume element associated to the metric $G_{SM}$ on $SM$. In local coordinates,
according to Proposition \ref{P-SM}, the energy of $\phi$ takes the form
\[
E_F(\phi, \O^n) =
{\frac{1}{\a_{n-1} } \int_{\O^n} \frac 12 }
\left( S^{ij} (x)\right) \frac{\partial \phi^\alpha}{\partial x^i} \frac{\partial \phi^\beta}{\partial x^j} h_{\alpha\beta}(\phi) dx,
\]
where
\[
S^{ij} (x) :=  \int_{S^{n-1}}  g^{ij}(x,y)   \frac{\det (g_{ij}(x,y))}{F(x,y)^n} d\sigma.
\]

By Nash theorem, $\N$ can be isometrically embedded in some Euclidean space $\gR^N$. In the sequel, we 
shall {\em assume that $\N$ is equipped with the metric induced by the Euclidean metric on $\gR^N$.}
In a local chart 
$(\O, \varphi= (x^1,\dots, x^n))$, such that $\varphi(\O)=\O^n$,
a smooth map $\phi:\O\to \N$ 
is identified with a map $u=\phi\circ \varphi^{-1} :\O^n\to\gR^N$ such that $u(x)\in \N$ for $\calL^n$-almost
every $x \in \O^n$.
Writing $u=(u^1,\ldots,u^N)$, we thus have:
\[
E_F(u,\O^n)=\frac 1{\a_{n-1}}\int_{\O^n}\frac 1{2}\left(\int_{S^{n-1}} \left(g^{\a \be}(x,y)\pa_\a u^i(x)\pa_\be u^j(x)\d_{ij}\right) \frac{\det g(x,y)}{F(x,y)^n}\,d\s(y) \right)\,dx
\]
where, we recall, summation over repeated indices $\a,\be=1,\ldots,n$ and $i,j=1,\ldots,N$ is adopted.
\br
In the Riemannian case, $g_{\a\be}(x,y)=\bar g_{\a\be}(x)$, and by \eqref{Riem-case-formula} we recover the formula
\[
E_F(u,\O^n) = \frac 1{2}\int_{\O^n}\left(\bar g^{\a \be}(x)\pa_\a {u}^i(x)\pa_\be {u}^j(x)\d_{ij}\right) \sqrt{\det \bar g(x)}
\,dx
\]
for the Dirichlet energy of maps defined on a Riemannian manifold $(\O^n,\bar g)$ (cf. \cite{GMM2008}).
In addition, by Schoen--Uhlenbeck density theorem \cite{SU}, in low dimension $n=2$, smooth maps from $\O^2$ to $\N$ are dense in $W^{1,2}(\O^2,\N)$ w.r.t. the strong $W^{1,2}$-convergence.
This property follows essentially thanks to the embedding of the Sobolev space $W^{1,2}(\O^2)$ in the class VMO of functions with vanishing mean oscillation.
\er

The following result shows that when $n\geq 3$, we can always 
reduce to the case of maps defined on a Riemannian manifold.
Let $\calS^{n\tim n}_+$ be the 
set of positive definite symmetric matrices in $\gR^{n\tim n}$, equipped with the topology induced by the Frobenius norm on $\gR^{n\tim n}$.

\begin{thmx}\label{T-tensor} 
\emph{Let $(\O, \varphi)$, $\varphi(\O)=: \O^n\subset \Rn$, be a local chart of a Finsler manifold $(M,F)$, where $n\geq 3$.
\begin{enumerate}
\item There exists a smooth matrix-valued map 
$$
g[n]:\O^n\to \calS^{n\tim n}_+
$$
such that, for every smooth map $u:\O^n\to\N$, the Finsler energy of $u$ is equal to the Dirichlet energy
of $u$ as a map defined on the Riemannian manifold $(\O^n,g[n])$.
More precisely, we have
\begin{equation}\label{loc-en-id}
E_F(u,\O^n)=E_{g[n]}(u,\O^n)\,,
\end{equation}
where
\[
E_{g[n]}( u,\O^n):=
\frac 12 \int_{\O^n}\left(g[n]^{\a \be}(x)\,\pa_\a u^i(x)\,\pa_\be u^j(x)\,\d_{ij}\right) \sqrt{\det g[n](x)}\,dx
\]
and $(g[n]^{\a \be}(x))$ is the inverse of the matrix $g[n](x)=(g[n]_{\a \be}(x))$.
\item The local matrices $g[n]$ are the coordinate representations of a globally defined 
smooth Riemannian metric on $M$. So,
the identity 
$E_F(u)=E_{g[n]}(u)$ holds globally on $M$ for every smooth map $u:M\to\N$.
\end{enumerate}
}
\end{thmx}
\begin{proof}
(1) For a given $x\in\O^n$, consider the matrix $A_n(x)\in \calS^{n\tim n}_+$ with entries
\begin{equation}
\label{Ap}
A^{\a \be}_n(x):=
\frac 1{\a_{n-1}} \int_{S^{n-1}} g^{\a \be}(x,y)\,\frac{\det g(x,y)}{F(x,y)^n}\,d\s(y) ,
\end{equation}
and  the energy density given for any $G\in\gR^{N\tim n}$ by
\begin{equation}
\label{density}
e_F(x,G):=\left( \frac 12\,\tr \left( G\,A_n(x)\,G^\top\right) \right)\,,\quad A_n(x)=\left( A^{\a \be}_n(x)\right)_{\a,\be=1}^n ,
\end{equation}
where $G^\top$ is the transpose of $G$.
With this notation, letting $D u=(D_\a u^i)_{i,\a=1}^{N,n}$, for any smooth map $ u:\O^n\to\N$ we have
\[ E_F( u,\O^n)=\int_{\O^n} e_F(x,Du)\,dx \,.\]

If $n\geq 3$, 
for every $A=\left( A^{\a \be}\right)\in \calS^{n\tim n}_+$ and $g=(g_{\alpha\beta})\in \calS^{n\tim n}_+$, 
letting $g^{-1}=\left( g^{\a \be}\right)$, we have
\begin{equation}
\label{equivalence}
A = ({\det g})^{\frac12} g^{-1}
\iff g=(\det A)^{\frac{1}{(n-2)}} A^{-1}
\end{equation}
for every $\a,\be=1,\ldots,n$.
We thus let
\beq\label{gp}
g[n](x):= (\det A_n(x))^{\frac{1}{(n-2)}} A_n(x)^{-1}\,, \quad n\geq 3\,,
\eeq
so that $g[n](x)\in \calS^{n\tim n}_+$ for every $x\in\O^n$, and we let $(g[n]^{\a \be}(x))$ denote the inverse of the matrix $g[n](x)$. 
We have
\[
A^{\a \be}_n(x)= g[n]^{\a \be}(x)\,\sqrt{\det g[n](x)} \,,
\]
and hence we obtain
\[
e_F(x,G) = \frac 12 \,
g[n]^{\a \be}(x)\,G_\a^i\,G_\be^j\,\d_{ij}
\,\sqrt{\det g[n](x)}\,,\quad G\in\gR^{N\tim n}.
\]
Since the function $x\mapsto g[n](x)$ is smooth, the assertion readily follows.

\noindent (2) {Let $z = z(x)$ be a coordinate change and let $J$ denote the corresponding 
 Jacobian matrix $\frac{\partial(z^1,\dots,z^n)}{\partial(x^1,\dots,x^n)}$.
If $A_{n,z}$ and $A_{n,x}$ denote, respectively, the matrix ${A_n}$ in the $z$ and $x$ coordinates, a direct calculation yields
\[
A_{n,z} = |\det J|^{-1} J\, A_{n,x} \,J^\top.
\] 
Substitution into the expression for $g[n]$ gives
\[
 {g[n]}_{z} =( {J^{-1}})^\top {g[n]}_x  \,J^{-1},
  \] 
which is the usual transformation law for the coefficients of a metric under a coordinate change. Thus the local metrics glue 
together to define a smooth metric $g[n]$ on $M$ and the energy identity \eqref{loc-en-id} holds globally, that is,  
$E_F(u)=E_{g[n]}(u)$ on $M$.}
\end{proof}
\br
In the critical dimension $n=2$, property \eqref{equivalence} fails.%
\footnote{In \cite{Mu25} a wrong formula is written in the critical case $p=n$, without affecting the subsequent results.
In fact, only the case $n>p$ was analyzed in the relaxation results there contained, since when $p\geq n$ smooth maps are dense in
$W^{1,p}(\O^n,\N)$.}
Moreover, in the Riemannian case, for $n\geq 3$, we have
\begin{equation}\label{A-Riem}
A^{\a \be}_n(x)= \bar g^{\a \be}(x)\,\sqrt{\det\bar g(x)}\,,
\end{equation}
and hence $g[n](x)=\bar g(x)$, $\fa\,x\in\O^n$.
\er

\vskip0.1cm
\par
Now, in any dimension $n\geq 2$,
recalling that $g^{\a\be}\det g=(\adj g)_{\a\be}$, equations  \eqref{Ap}--\eqref{density} become
\begin{equation}
\label{A2}
e_F(x,G)=\frac 12\,G^i_\a\,A^{\a\be}_n(x)G^i_\be\,,\quad
A^{\a \be}_n(x)=\frac 1{\a_{n-1}} \int_{S^{n-1}} \frac{(\adj g)_{\a \be}(x,y)}{F(x,y)^n}\,d\s(y)\,.
\end{equation}
Following \cite{MY}, a Riemannian metric on $M$ is given by $\wid g=\wid g_{\a\be}dx^\a\otimes dx^\be$, where the inverse 
$(\wid g^{\a\be})=(\wid g_{\a\be})^{-1}$ of $( \wid g_{\a\be})$ is defined by
$$
\wid g^{\a\be}(x):=V_n(x)^{-1}A_n^{\a\be}(x)\,,\quad V_n(x):=\frac 1{\a_{n-1}} \int_{S^{n-1}} \frac{\det g(x,y)}{F(x,y)^n}\,d\s(y)\,,\quad x\in\O^n\,,
$$
where $A_n^{\a\be}(x)$ is as in \eqref{A2}.
One then has
   \begin{equation}\label{pn}
{ E_F(u,\O^n)= \frac 12 \int_{\O^n} \wid g^{\a\be}(x)\,\pa_\a u^i(x)\,\pa_\be u^j(x)\,\d_{ij}\,V_n(x)\,dx\,.}
   \end{equation}
Therefore, regarding $\phi$ as a map from the Riemannian manifold $(M,\wid g)$, one obtains the global expression
$$ 
 E_F(\phi)=\frac 12\int_M \tr[(d\phi_x)^*(d\phi_x)]\,{\textrm e}^{f(x)}\,d \vol_{\wid g}(x), 
 $$
where
 \begin{equation}\label{fn}
{e^{f(x)} = \frac{V_n}{\sqrt{\det(\wid g(x))}}\,,\quad f(x)= \log V_n -\frac 12\,\log\det(\wid g(x))\,.}
  \end{equation}
Thus, according to \cite{CJW}, harmonic maps from Finsler manifolds to Riemannian manifolds can be viewed as $f$-harmonic maps between 
Riemannian manifolds.
\subsection{Local bounds}\label{ss:loc-bounds}
{Throughout the local analysis, we choose a coordinate chart $(U,\varphi)$ and an open 
set $\Omega$ with compact closure $\overline\Omega\subset U$, and set $\Omega^n=\varphi(\Omega)$. Smoothness and strong 
convexity imply uniform upper and positive lower bounds for the eigenvalues of the fundamental tensor on 
$\overline{\Omega^n}\times S^{n-1}$. 
This implies that the matrix $A_n$, and for $n>2$ the associated metric $g[n]$, satisfy uniform ellipticity 
bounds on $\overline{\Omega^n}$.}
Under these assumptions, we can find positive 
constants $0<c_1 \leq c_2<\i$, such that
\[ 
c_1|y|\leq F(x,y)\leq c_2|y|\quad\forall\,(x,y)\in \O^n\tim\Rn \cong T\O^n
\]
and a positive real constant $\hat C=\hat C(F,\O^n)>1$, such that, for every smooth
map $u:\O^n\to\N$, 
\begin{equation}
\label{energybound}
\hat C^{-1} \int_{\O^n}|Du|^2\,dx\leq E_{F}(u,\O^n) \leq \hat C \int_{\O^n}|Du|^2\,dx\,.
\end{equation}
In addition, there exists a real constant $C=C(F,\O^n)>1$,  
such that, for every $x\in\O^n$ and $\tau \in \Rn$,
\begin{equation}
\label{bound}
\frac 1C\,|\tau|^2\leq |\tau|_{g[n](x)}^2\leq C\,|\tau|^2\,,\quad  |\tau|_{g[n](x)}^2:=\tau^\top g[n](x) \tau \,.
\end{equation}
On account of Theorem \ref{T-tensor}, we are now in a position to apply the local results about the relaxed energy 
obtained in \cite{GMM2008,Mu25}. In the next section, we briefly recall these results.
%
%
\section{Relaxed energy}
\label{Sec:rel}
We deal with local results, and we consider maps $u:\O^n\to\RN$, where $\O^n$ is a smooth and bounded 
domain in $\Rn$, with $n\geq 3$, equipped with the metric tensor $g[n] (x)$ defined by \eqref{gp}. Without 
loss of generality, we shall thus assume that the bounds in \eqref{energybound} and \eqref{bound} are satisfied.
Furthermore, we assume that the $m$-dimensional Riemannian manifold $\N$ is smooth, compact, embedded 
in $\RN$, and equipped with the induced metric. For ${\mathcal F}=L^2,$ $W^{1,2}$, or $C^\i$, we thus denote
$$
{\mathcal F}(\O^n,\N):=\{u\in {\mathcal F}(\O^n,\gR^{N})\,:\, u(x)\in \N \,\,{\textrm{for $\calL^n$-almost every }} x\in \O^n\}\,.
$$

In the critical dimension $n=2$, by Schoen--Uhlenbeck density theorem \cite{SU}, 
and using the convexity of the energy functional, the dominated convergence theorem, and a projection argument 
on the target manifold $\N$, it turns out that for every $u\in W^{1,2}(\O^2,\N)$ we can find a
sequence of smooth maps $\{u_k\}\sb C^\infty(\O^2,\N)$ strongly converging to $u$ in
$W^{1,2}(\O^2,\RN)$, such that
$$
\lim_{k\to\infty}E_{F}(u_k,\O^2)=E_{F}(u,\O^2)\,.
$$
\par If the dimension $n \geq 3$, by applying Theorem \ref{T-tensor}, we have
$$ E_{F}(u,\O^n)=E_{g[n]}(u,\O^n)\,,\quad n\geq 3\,, $$
with $g[n]$ depending on the matrix $A_n$ in \eqref{Ap} through the formula in \eqref{gp}.

Following Lebesgue--Serrin's approach, the \textit{relaxed energy} is defined for any map $u\in L^2(\O^n,\N)$ by
\beq\label{Irel}
\ba{r}
\wid E_{g[n]}(u,\O^n):=  \inf \Bigl\{\liminf\lm_{k\to\i}
E_{g[n]}(u_k,\O^n)  \mid  \{u_k\}\sb C^\i({\O^n},\N)\,, \qquad \\
\qquad u_k\to
u\,\,{\text{strongly in}}\,\, L^{2}(\O^n,\RN) \Bigr\} .
\ea
\eeq
{By the energy bounds \eqref{energybound} and weak compactness, every map $u\in L^2(\Omega^n,\mathcal N)$ 
with finite relaxed energy belongs to $W^{1,2}(\Omega^n,\mathcal N)$.}
In addition, by the convexity of the energy functional, the {\em energy gap}
\beq\label{Igap}
\gG_{g[n]}(u,\O^n ):= \wid E_{g[n]}(u,\O^n) -E_{g[n]}(u,\O^n ) \,,\quad u\in W^{1,2}(\O^n,\N)\,,
\eeq
is always non-negative.

In the Euclidean case, i.e. when $g[n](x)$ is the identity tensor in $\gR^{n\tim n}$, the explicit formula of the relaxed energy is known 
when the target space is equal to the unit $2$-sphere in $\gR^{3}$. Therefore, from now on we shall restrict to 
the case when $\N=\Sph^2$, where
\[
\Sph^2=\{ z \in \gR^{3}\,:\,|z|=1\}\,.
\]
\par In order to write the explicit formula of the relaxed energy, some notation is in order.
\subsection{Metric on the exterior algebra}
Denote by $I(k,m)$ the class of ordered multi-indices $\a$ in $\{1,\ldots,m\}$ of
length $|\a|$ equal to $k$, i.e., $\a=(\a_1,\ldots,\a_k)$ where $1\leq
\a_1<\cdots<\a_k\leq m$, and, for convenience, $I(0,m):=\{0\}$.
Moreover, let $\ol\a$ be the element in $I(m-k,m)$ which complements
$\a$, and $\s(\a,\ol\a)$ the sign of the permutation that
reorders the multi-index $(\a,\ol\a)$ in the natural way.
\par Let $(e_i)_{i=1}^n$ and $(\e_j)_{j=1}^N$ be the
canonical bases in $\Rn$ and $\RN$, respectively. The dual bases of covector are denoted by $(d x^i)_{i=1}^n$ and $(d z^j)_{j=1}^N$.
Also, for $\a\in I(k,n)$ and $\be\in
I(h,N)$, the corresponding unit {\em simple} multi-vectors are $e_\a:=e_{\a_1}\wdgc
e_{\a_k}$ and $\e_\be:=\e_{\be_1}\wdgc \e_{\be_h}$.
Moreover, $\wedge_n\gR^{n+N}$ is the space of $n$-vectors $\x$ in
$\gR^{n+N}$, so that every $\x\in \wedge_n\RnN$ can be
written as
$$
\x=\sum_{|\a|+|\be|=n}\x^{\a\be}e_\a\wdg\e_\be\,,\qquad
\x^{\a\be}\in\gR\,.
$$
\par If $G:\Rn\to\RN$ is a linear map, we also
denote by $G$ the matrix in $\gR^{N\tim n}$ associated to
$G$ with respect to the standard bases. For multi-indices
$\a\in 
{I(n-k,n)}$ and $\be\in 
{I(k,N)}$, where $1\leq k\leq\min\{n,N\}$, we denote by $G^{\be}_{\ol\a}$ the minor of order $k$ of $G$ with rows $\be$
and columns $\ol\a$, and by
$ M^\be_{\ol\a}(G):= \det G^{\be}_{\ol\a}$ its determinant, where by definition we set
$ M^0_0(G):= 1$.
\par For $G\in \gR^{N\tim n}$, the vectors $e_i+G e_i\in\RnN$,
$i=1,\ldots,n$, yield a basis of the tangent $n$-plane to the
graph of the linear map $G$ in $\RnN$.
The {\em simple} $n$-vector
\beq\label{MG2} M(G):=(e_1+G
e_1)\wdg\cdots\wdg(e_n+G e_n)\in\LL_n\RnN
\eeq
identifies the graph of $G$, and the unit $n$-vector $\x_G:=\frac{M(G)}{| M(G)|}$ in fact orients such
an $n$-plane.
Notice that the map $G\mapsto M(G)$ from $\gR^{N\times n}$ to $\wedge_n\RnN$
is injective, as
\beq\label{MG} M(G)=
\sum_{|\a|+|\be|=n}\s(\a,\ol\a)\,M^{\be}_{\ol\a}(G)\,
e_\a\wdg\e_\be\,. 
\eeq
\par The following Laplace's formulas hold true (cf. \cite[Lemma~2.1]{GMM2008}):
\bl\label{Llapl} Let $L:\Rn\to\Rn$ be a non-singular linear
map. Then for any $0\leq|\a|=|\g|\leq n$
$$ \s(\g,\ol\g)\,\s(\a,\ol\a)\, M^{\ol\a}_{\ol\g}(L)=(\det L)\,M^{\g}_{\a}(L^{-1})\,. $$
\el
\par For any square matrix $L\in \gR^{n\tim n}$, let
$\calL_L:\wedge_n\RnN\to\wedge_n\RnN$ be the linear map defined by
\beq\label{DL}
\calL_L(\x):= \sum_{|\a|+|\be|=n}\s(\a,\ol\a)\,
\x_L^{\a\be}e_\a\wdg\e_\be\,,\qquad\x_L^{\a\be}:=\sum_{|\g|=|\a|}\s(\g,\ol\g)\,\x^{\g\be}\,M^{\ol\g}_{\ol\a}(L)\,,
\eeq
if $\,\x=\ds\sum\lm_{|\g|+|\be|=n}\x^{\g\be}e_\g\wdg\e_\be\in\LL_n\RnN$.
It turns out (cf. \cite[Lemma~2.3]{GMM2008}) that $\calL_L(M(G))=M(GL)$ for any $G\in \gR^{N\tim n}$.
Moreover, if $\det L\neq 0$, then $\calL_L$ is bijective and
\beq\label{LMG}
{\calL_L}^{-1}=\calL_{L^{-1}}\,.
\eeq

Let now $g(x)$ be a smooth metric tensor on $\O^n$. For every $x\in\O^n$, the metric 
$g(x)=(g_{\a\be}(x))$ on $\Rn\simeq T_x\O^n$ induces a metric on the whole exterior algebra. In particular, we have
\[
\lan \tau,\eta\rangle_{g(x)}=\lan \wedge_k(g(x))\tau,\eta\rangle,\quad \fa\,\tau,\eta\in\Lambda_k\gR^n ,
\]
so that
\[
|\tau|_{g(x)}= {|\big(\wedge_k(g(x)^{1/2}) \big)\tau| },    \quad \fa\,\tau \in\Lambda_k\gR^n
\]
where $g^{1/2}$ is the unique positive definite symmetric matrix $\wid g \in \calS^{n\tim n}_+$ such that $\wid g^2=g$.

Finally, we let  $L=L(x)$ be  the unique matrix in $\calS^{n\tim n}_+$ satisfying
\beq\label{Lx}
L(x) L(x)^\top={\det
g(x)}^{1/\gp} g(x)^{-1}\,.
\eeq
The following property is proved in \cite{GMM2008}.
\bp\label{PFA2} Let $n,N\geq\gp$ be integer. If $\x=\tt\wdg\y\in
\wedge_{n-\gp}\Rn\otimes\wedge_\gp\RN$ and $L=L(x)\in \gR^{n\tim n}$ is the
non-singular matrix given by \eqref{Lx} for some $x\in \O^n$, then
$$\calL_L(\tt\wdg {\eta})=(\det L)(\LL_{n-\gp}L^{-1}(\tt)\wdg\y)= \LL_{n-\gp}(g^{1/2})(\tt)\wdg\y\,, $$
where $g=g(x)$ and $\calL_L$ is given by Def.~\eqref{DL}. \ep
\subsection{Minimal connection of the singularities}
\par For $k=0,\ldots,n$ integer, the vector space of $k$-currents in $\D_k(\O^n)$ is the dual of the space 
of compactly supported and smooth $k$-forms in $\D^k(\O^n)$.
Referring to \cite{GMSl-1} for further details on the general theory of currents, we recall here that in case $k\geq 1$, 
the boundary of a current $\GG\in\D_k(\O^n)$ is the $(k-1)$-current $\pa\GG \in\D_{k-1}(\O^n)$ whose action is given by
\[
\lan \pa\GG,\y\ran:=\lan \GG,d\y\rangle\,,\quad \y\in\D^{k-1}(\O^n)\,.
\]

Let $g(x)$ be a smooth metric tensor on $\O^n$. The {\em $g$-comass} $\Vert\o\Vert_g$ of a $k$-form $\o\in\D^k(\O^n)$ is
defined by
\beq\label{comass}
\Vert\o(x)\Vert_{g(x)}:=\sup\{\lan\o(x),\x\ran \mid \x\in\wedge_k \Rn\,\,{\text{simple}},\,\,|\x|_{g(x)}\leq 1\}\,,
\qquad x\in \O^n\,,
\eeq
and the $g$-mass of a current $\GG\in\D_k(\O^n)$ by
\beq\label{gmass}
\gM_g(\GG):=\sup\{ \lan \GG , \o \ran \mid\o\in\D^k(\O^n)\,,\,\,\Vert\o(x)\Vert_{g(x)}\leq
1\,\,\fa\,x\in \O^n\}\,.
\eeq

If $g(x)\equiv\d_{\a\be}$, they agree with the standard comass and mass, respectively. Assume now that $\GG$ is an integer multiplicity (i.m.) rectifiable current in $\R_k(\O^n)$. This means that
\[
\lan \GG,\o\ran=\int_\G \t(x)\lan \o(x),{\tau(x)}\ran\,d\Ha^k(x) \quad\fa\,\o\in\D^k(\O^n)\,,
\]
where $\G$ is a $k$-rectifiable subset of $\O^n$, with $\Ha^k(\G)<\i$,
the multiplicity function $\t:\G\to[0,+\infty)$ is $\Ha^k\pri\G$-summable and integer valued, and $\tau:\G\to\wedge_k\Rn$ is a
$\Ha^k\pri\G$-measurable function such that $\tau(x)$ is a simple $k$-vector, with $|\tau(x)|=1$ in terms of the Euclidean metric, orienting the approximate tangent $k$-space to $\G$ at $\Ha^k$-almost every $x\in\G$.
In that case, the notation $\GG=\qu{\G,\t,\tau}$ is conventionally adopted, and by \eqref{gmass} we have
\[
\gM_g(\GG) =
\int_{\G}\t(x)\,|\tau(x)|_{g(x)}\, d\Ha^{k}(x)\,.
\]
{If $\Gamma$ is the current induced by an injective rectifiable curve $\gamma$ in $\O^n$, parametrized by arc length, then}
\beq\label{Mg-curve}
\gM_g(\GG)=\int_0^L|\g'(s)|_{g(\g(s))}\,ds\,.
\eeq

Let now $\o_{\SPd} = \iota^*\widetilde\omega$ denote the {\em volume $\gp$-form on $\SPd$, where
$\iota:\mathbb S^2\hookrightarrow\mathbb R^3$ is the inclusion and}
$$
\widetilde\omega
=z^1dz^2\wedge dz^3
+z^2dz^3\wedge dz^1
+z^3dz^1\wedge dz^2, 
\quad d\widetilde\omega=3\,dz^1\wedge dz^2\wedge dz^3
\quad\mathrm{on}\,\,\mathbb R^3,
$$
so that 
$$
\lan\qu{\SPd},\o_{\SPd}\ran=\int_{\SPd}\o_{\SPd}=\Ha^\gp (\SPd)\,,
$$
where $\qu{\SPd}$ is the $\gp$-current in $\R_\gp(\gR^{3})$ acting by integration 
of smooth 2-forms on $\SPd$ (with respect to the natural orientation).
\par Let $n\geq 3$. To every Sobolev map $u\in W^{1,\gp}(\O^n,\SPd)$,
we associate the $(n-3)$-current
$\rP(u)$ in $\O^n$ given by
\beq\label{PuSd}
 \lan\rP(u),\eta\ran :=\frac
1{\Ha^\gp (\SPd)}\int_{\O^n}d\eta\wdg u^*\o_{\SPd}\,,\quad \eta\in \D^{n-3}(\O^n)\,,
\eeq
where the pull-back $\gp$-form $u^*\o_{\SPd}$ is defined $\calL^n$-a.e. on $\O^n$ in terms of the approximate differential.
\par The current $\rP(u)$ in \eqref{PuSd}
describes the relevant {\em singularities} of maps $u$ in $W^{1,\gp}(\O^n,\SPd)$, compare \cite{GMSl-2}.
If e.g. $n=3$ and $u\in W^{1,2}(\O^3,\Sph^{2})$ is smooth outside a discrete singular set
$\SS(u)=\{a_j\mid j=1,\ldots m\}$, we have
\beq\label{Pv} \rP(u)= - \sum_{j=1}^m \DD_j\,\d_{a_j}\,, \eeq
where $\DD_j\in\gZ$ is the {\em degree} of $u$ around the point $a_j$, and $\d_a$ is the unit Dirac measure at $a$.

\smallskip

For e.g. the vortex map $u_V(x)=x/|x|\in W^{1,2}(B^3,\Sph^{2})$, where $B^3$ is the unit ball centered at the origin $0_{{\gR^3}}$, we get
$ \rP(u_V)=-\d_{0_{{\gR^3}}}$.

In high dimension $n\geq 4$, if $u\in W^{1,\gp}(B^n,\Sph^\gp)$ is e.g. given by
\[
u(x)=\frac{\wid x}{|\wid x|}\,,\qquad x=(\wid x, \wih x)\in \gR^{3}\tim\gR^{n-3}\,,
\]
the singular set of $u$ is the $(n-3)$-dimensional disk
$$
\DD^{n-3}:=\{(0_{\gR^{3}},\wih x)\in\gR^n\,:\, |\wih x|\leq 1\}\,.
$$
Moreover, denoting by $\qu{\DD^{n-3}}$ the current obtained by integration of $(n-3)$-forms on the disk $ \DD^{n-3}$, equipped with the natural orientation induced by the canonical basis in $\Rn$, we have:
\[
\rP({u})=-\qu{\DD^{n-3}}\,.
\]

Given a current $\rP\in\D_{n-3}(\O^n)$, we denote by
\beq\label{intm}
m_{i,\O^n}^g(\rP)
:=  \inf\bigl\{\gM_g(\GG)\mid \GG\in\R_{n-\gp}(\O^n)\,,\quad \pa \GG
=\rP \bigr\}
\eeq
the {\em integral $g$-mass} of $\rP$ {\em
relative to $\O^n$}.
{We say that $\rP$ admits a finite-mass integer rectifiable filling in $\Omega^n$ if 
there exists $\Gamma\in\mathcal R_{n-2}(\Omega^n)$ with $\partial\Gamma=\rP$ in $\Omega^n$ and 
$\mathbf M_g(\Gamma)<\infty$. Equivalently, $m_{i,\Omega^n}^g(\rP)<\infty$.}
{If $m_{i,\Omega^n}^g(\rP)<\infty$, the infimum is attained. Indeed, subtracting a fixed finite-mass integer rectifiable filling 
from a minimizing sequence produces integer rectifiable cycles with uniformly bounded mass. 
{Federer}--Fleming compactness \cite{FF} and lower semicontinuity of the $g$-mass then yield a minimizing filling.}
Therefore,
an i.m. rectifiable current $\GG\in\R_{n-\gp}({\O^n})$ is called an {\em
integral $g$-minimal connection} of $\rP$ {\em allowing
connections to the boundary} of $\O^n$ if $\pa \GG=\rP$
and $\gM_g(\GG)=m_{i,\O^n}^g(\rP)$, see \cite[Section~4.2.6]{GMSl-2}.

If e.g. $n=3$ and $u=u_V$ is the vortex map in $W^{1,2}(B^3,\Sph^{2})$, then the integral $g$-mass of $\rP(u)$ is 
given by the 1-current $\GG$ in $\R_1(B^3)$ given by the integration along a rectifiable curve $\g$ connecting the 
origin $0_{{\gR^3}}$ to a point at the boundary of $B^3$ in such a way that the $g$-mass in \eqref{Mg-curve} is 
minimal among such curves.
\subsection{The \texorpdfstring{{relaxation}}{relaxation} formula}
Assume that the smooth metric tensor $g(x)$ satisfies the bound
\[
\frac 1C\,|\tau|^2\leq |\tau|_{g(x)}^2\leq C\,|\tau|^2\,,\quad  |\tau|_{g(x)}^2:=\tau^\top g(x) \tau
\]
for every $x\in\O^n$ and for some absolute real constant $C>1$.
The relaxed energy $\wid E_g(u,\O^n)$ is defined as in \eqref{Irel}, where $g[n]=g$ and, we recall, $\N=\Sph^\gp$.

The following result is proved in \cite{GMM2008}, see also \cite{Mu25}.
\bt\label{T-rel}
Let $n\geq 3$ and let $u\in L^\gp(\O^n,\Sph^\gp)$. Then
\[ \wid E_g(u,\O^n)<\i \iff u \in W^{1,\gp}(\O^n,\Sph^\gp)\,.
\]
In that case, moreover, we have
\[
\wid E_g(u,\O^n) =E_g(u,\O^n) +\Ha^{\gp}(\Sph^{\gp})\cdot m_{i,\O^n}^g(\rP(u))\,.
\]
\et
\section{The case of Finsler structures}\label{Sec:results}
For the case of a Finsler structure, we first discuss the explicit formula of the relaxed energy in dimension $n\geq 3$.
Then, in the critical dimension $n=2$, we address the bubbling phenomenon. 

We deal with local results, and we consider maps $u:\O^n\to\N$, where $\O^n$ is a bounded domain in $\Rn$, $F$ is 
a smooth Finsler structure on $\O^n$, and $\N$ is chosen as in the previous sections.
For every map $u\in L^2(\O^n,\N)$,  we let
\[
\ba{rcl}
\wid E_{F}(u,\O^n):=  \inf \Bigl\{\liminf\lm_{k\to\i}
E_{F}(u_k,\O^n) & \mid & \{u_k\}\sb C^\i({\O^n},\N)\,, \\
&& u_k\to
u\,\,{\text{strongly in}}\,\, L^{2}(\O^n,\RN) \Bigr\}\,.
\ea
\]
\subsection{The relaxation formula in the Finsler case}\label{ss:rel-Finsler-case}
In the critical dimension $n=2$, we have already seen that
$$ \wid E_{F}(u,\O^n) = E_{F}(u,\O^n), \quad\fa\, u\in W^{1,2}(\O^n,\N) \,. $$
Now, we assume that $n\geq 3$ and $\N=\Sph^\gp$.
On account of Theorem \ref{T-tensor}, since the bounds \eqref{bound} are satisfied, 
we infer that for every $u\in L^\gp(\O^n,\Sph^\gp)$,
\[ \wid E_{F}(u,\O^n)<\infty \quad\Longleftrightarrow\quad  u\in W^{1,\gp}(\O^n,\Sph^\gp)\,.
\]
Provided that the open set $\O^n$ is equipped with the metric tensor $g=g[n]$ given by \eqref{gp}, 
which depends on the Finsler structure $F$ on $\O^n$ through formula \eqref{Ap}, 
by applying Theorem \ref{T-rel} to maps $u\in W^{1,\gp}(\O^n,\Sph^\gp)$, we can prove the following. 
\begin{thmx}\label{Finsler-gap}
\emph{Under the previous assumptions, the Finsler energy gap of a map $u\in W^{1,\gp}(\O^n,\Sph^\gp)$ is given by
\[ \wid E_F(u,\O^n)-E_F(u,\O^n)
= \Ha^\gp(\Sph^\gp)\cdot m_{i,\O^n}^{g[n]}(\rP(u))<\i \,,
\]
where $m_{i,\O^n}^{g[n]}(\rP(u))$ is equal to the minimal $g[n]$-mass among the currents $\GG\in\R_{n-\gp}(\O^n)$ 
satisfying $\pa {\GG}= \rP(u)$,
and $\rP(u) \in \D_{n-3}(\O^n)$ is the current of the singularities of the Sobolev map $u$ as defined in \eqref{PuSd}.
}
\end{thmx}

Next, we will discuss the formula of the $g[n]$-mass of a current $\GG\in\R_{n-\gp}(\O^n)$ in terms of the Finsler 
structure $F$ on $\O^n$.
First, we consider the case $n=3$.

Recall that the $g[3]$-mass of a current $\GG\in\R_1(\O^3)$ is given by
\[
\gM_{g[3]}(\GG) =
\int_{\G}\t(x)\,|\tau(x)|_{g[3](x)}\, d\Ha^{1}(x)\,,\quad \GG=\qu{\G,\t,\tau}\ ,
\]
where according to the previous notation, 
\[
g[3](x)=\adj A_{3}(x) \,,
\]
with $A_{3}(x)=( A^{\a \be}_{3}(x))$ given according to \eqref{A2} by
\[
A^{\a \be}_{3}(x)= \frac 1{4\pi} \int_{S^{2}} g^{\a \be}(x,y)\,\frac{\det g(x,y)}{F(x,y)^3}\,d\s(y) \,.
\]

Now, using the Finsler structure in order to compute the size of the orienting unit vector $\tau(x)\in S^{2}$, we 
may consider the
{\em $F$-mass} of the $1$-current $\GG$ given by
\beq\label{F-mass}
\gM_F(\GG):=\int_{\G}\t(x)\,F(x,\tau(x))\,\dd\Ha^1(x)\,,\quad \GG=\qu{\G,\t,\tau}\in\R_1(\O^3)\,.
\eeq
\par It turns out that $\gM_{g[3]}(\GG)=\gM_F(\GG)$ if and only if
\[
\tau^\top \left(\adj A_{3}(x)\right) \tau = F(x,\tau)^2 \quad \fa\, (x,\tau)\in \O^3\tim\gR^3 \,,
\]
and we already know that the latter property is satisfied if and only if $F$ is Riemannian,
\[ F(x,y)^2=\bar g_{\a\be}(x) y^\a y^\be \quad \fa\, (x,\tau)\in \O^3\tim\gR^3 \,.
\]
In that case, by \eqref{equivalence} the metric tensor satisfies
\[
\bar g(x)= \adj A_{3}(x) \iff A^{\a \be}_{3}(x)= \bar g^{\a \be}(x)\,\sqrt{\det\bar g(x)} \,.
\]
\par On the other hand, if the Finsler metric is not reversible, i.e., if $F(x,-y)\neq F(x,y)$,
according to \eqref{F-mass} it turns out that the current $-\GG=\qu{\G,\t,-\tau}$ obtained by inverting 
the orientation to $\GG$ in general satisfies
\[
\gM_F(-\GG) \neq \gM_F(\GG)
\]
whereas by the definition of $g[3]$-mass we clearly have
\[
\gM_{g[3]}(-\GG) = \gM_{g[3]}(\GG) \,.
\]
\par However, 
we do not have an explicit formula of the tensor $g[3]=\adj A_3(x)$ yielding to a more precise knowledge 
of the value $|\tau|_{g[3](x)}$ for vectors $\tau\in\gR^3$.
\par
More generally, an explicit expression of the quantity
\[
|\tau|_{g[n](x)}\,, \quad\fa\,x\in\O^n,\,\,\tau\in\wedge_{n-\gp}\Rn
\]
in terms of the Finsler structure and of $\tau$, would give an explicit formula of the $g[n]$-mass of a current 
$\GG\in\R_{n-\gp}(\O^n)$ in terms of $F$, for any $n\geq 3$. 
\br
{Let $n\geq 3$, and assume that $F$ is a Finsler structure on $\Omega^n\subset\mathbb R^n$, such that
$F(x,y)=F(y)$, that is, $F$
is a smooth (strongly convex) Minkowski norm on $\Omega^n\subset\mathbb R^n$
in the standard coordinates. 
Then the fundamental tensor $g(y)$ is independent of $x$, and the positive definite matrix
\begin{equation}\label{An}
A_n=\frac{1}{\alpha_{n-1}}\int_{S^{n-1}}
g(y)^{-1}\frac{\det g(y)}{F(y)^n}\,d\sigma(y)
\end{equation}
is constant. Consequently, the Riemannian metric
\[
g[n]=(\det A_n)^{1/(n-2)}A_n^{-1}
\]
is constant, i.e., is independent of $x$. 
Constancy of $g[n]$ does not imply that its induced norm on $\Lambda_{n-2}\mathbb R^n$ is a fixed multiple of the 
Euclidean norm. Nevertheless, the corresponding minimal-connection problem can be reduced exactly to a Euclidean 
one by a linear transformation.
Indeed, let $L={g[n]}^{1/2}$ be the positive definite square root of $g[n]$. Then, for every simple $(n-2)$-vector $\tau$,
\[
|\tau|_{g[n]}=|\Lambda_{n-2}L\,\tau|.
\]
The area formula therefore gives
\[
M_{g[n]}(\Gamma)=M(L_\#\Gamma),
\qquad \forall\,\,\Gamma\in\mathcal R_{n-2}(\Omega^n).
\]
Moreover, pushforward commutes with boundary:
\[
\partial(L_\#\Gamma)=L_\#(\partial\Gamma).
\]
As $L$ is invertible, it induces a bijection between the admissible currents in $\Omega^n$ and those in $L\Omega^n$. Hence
\[
{m^{g[n]}_{i,\Omega^n}(\rP(u))
=m^{\mathrm{Eucl}}_{i,L\Omega^n}(L_\#\rP(u)),}
\]
where the boundary conditions are understood in the respective open domains and $m^{\mathrm{Eucl}}$ 
denotes the quantity in \eqref{intm} computed using the Euclidean mass.
Applying the energy gap formula, for every $u\in W^{1,2}(\Omega^n,{\Sph^2})$, we obtain
\[
{\widetilde E_F(u,\Omega^n)
=E_F(u,\Omega^n)+4\pi\,m^{\mathrm{Eucl}}_{i,L\Omega^n}(L_\#\rP(u)).}
\]
Thus $g[n]$-minimal connections correspond, through $L$, to Euclidean minimal connections for the transformed 
domain and singularity current.
\vskip0.1cm
In the special case $g[n]=cI_n$, with $c>0$, the mass satisfies
\[
M_{g[n]}(\Gamma)=c^{(n-2)/2}M(\Gamma),
\]
and the formula simplifies to
\[
\widetilde E_F(u,\Omega^n)
=E_F(u,\Omega^n)+4\pi c^{(n-2)/2}
m^{\mathrm{Eucl}}_{i,\Omega^n}(\rP(u)).
\]
For a general constant metric, the directional dependence of the mass must be retained. Reversibility of $F$ is 
not needed for the preceding argument.}
\er

\subsubsection{Extending the construction: an example}\label{sss:extension}

Let $q>2$ and let $\O\subset \mathbb{R}^3$ be an open set of $\mathbb{R}^3$. On $\O$ consider the 
{$\ell^q$-norm}
\[
F(x,y):=\Vert y\Vert_q:=\left(|y_1|^q+|y_2|^q+|y_3|^q\right)^{1/q}\,,\quad y=(y_1,y_2,y_3)\,.
\]
This norm does not satisfy the strong-convexity hypothesis of our Finsler framework. Nevertheless, 
we will show that it still defines a positive-definite quadratic energy.

The function $F^2$ is $C^2$ on $\mathbb R^3\setminus\{0\}$, and hence
 \begin{equation}\label{fund-tens-q-norm}
  g(y)= \left(g_{ij}(y)\right) = \left(\frac12\frac{\partial^2F^2}{\partial y_i\partial y_j}(y)\right)
  \end{equation}
is a continuous symmetric matrix field on $\mathbb R^3\setminus\{0\}$. However, $g$ becomes singular, i.e., $\det g=0$, 
whenever at least one coordinate vanishes,
and hence the Ellipticity condition iii) in Definition \ref{def-Finsler} is violated.
Now, the entries of $\cof g$,\footnote{Observe that being $g$ a symmetric matrix, $\cof g = \adj g$} the cofactor matrix of $g$, 
are polynomial functions in the entries of $g$, which are well defined and continuous even where $g$ is singular. 
On the set where $g$ is invertible, $(\det g)g^{-1}=\cof g$. Thus $\cof g$ provides a continuous extension of 
the product $(\det g)g^{-1}$ across the directions where $g$ is singular.
So, \textit{extending our original definition}, we may write
\begin{equation}\label{cofactor-average-matrix}
A_3=\frac1{4\pi}\int_{S^2}\frac{\cof g(y)}{F(y)^3}\,d\sigma(y).
  \end{equation}
Taking into account that $F$ is strictly positive on $S^2$ and that
$y\mapsto\frac{\cof g(y)}{F(y)^3}$
is continuous and bounded on $S^2$, the above integral is well defined and finite. Actually, we will show that the 
matrix $A_3$ is positive definite.

Using \eqref{fund-tens-q-norm} yields
\[
g_{ij}(y)= \frac{(q-1)F(y)^q|y_i|^{q-2}\delta_{ij}
-(q-2)|y_i|^{q-1}|y_j|^{q-1}
\sgn(y_i)\sgn(y_j)}{F(y)^{2q-2}},
\]
which, for $q>2$, holds at every $y\ne0$, including points with zero coordinates, with $\sgn(0)=0$.
Using the formula above,
we obtain e.g.
\[
(\cof g)_{33}(y)
=
\frac{(q-1)|y_1y_2|^{q-2}}{F(y)^{3q-4}}
\left[F(y)^q+(q-2)|y_3|^q\right].
\]
Invariance under permutation of coordinates shows that the diagonal entries $A^{11}_3= A^{22}_3= A^{33}_3$ of $A_3$ 
agree and are equal to
$$
a(q):=\frac{q-1}{4\pi}
\int_{S^2}
\frac{|y_1y_2|^{q-2}
\left[F(y)^q+(q-2)|y_3|^q\right]}
{F(y)^{3q-1}}\,d\sigma(y),
$$
where $d\sigma$ is the usual positive surface measure of $S^2$.
In a similar way, as for the off-diagonal entries of $\cof g$, we compute e.g. 
\[
(\cof g)_{13}(y)
=
\frac{(q-1)(q-2)}{F(y)^{3q-4}} |y_2|^{q-2}|y_1y_3|^{q-1}\sgn(y_1)\sgn(y_3).
\]
We claim that the off-diagonal entry $A_3^{13}$ of $A_3$ vanishes identically. In fact,
consider e.g. the reflection with respect to the first coordinate, 
$R(y_1,y_2,y_3)=(-y_1,y_2,y_3)$.
All the absolute-value factors remain unchanged, and then
$F(Ry)=F(y)$, but $\sgn(y_1)$ changes sign. Therefore
\[
(\cof g)_{13}(Ry) =-(\cof g)_{13}(y).
\]
Since reflection preserves the sphere $S^2$ and its positive surface measure, 
$A_3^{13}=-A_3^{13}$, and hence
\[
A_3^{13}=0,
\]
as claimed.
The same argument applies to every off-diagonal entry, which implies that
\[
A_3=a(q)I_3\,.
\]
Now, the integrand defining $a(q)$ is continuous and nonnegative on $S^2$, and strictly positive on the open 
set where $y_1y_2\neq 0$. As a consequence, $a(q)>0$, and $A_3=a(q)I_3$ is then positive definite as claimed.

For an open set $\Omega\subset\mathbb R^3$ and $u\in W^{1,2}(\Omega,\mathbb R^N)$, we can now define the 
quadratic energy associated with the cofactor average matrix \eqref{cofactor-average-matrix} by
$$
E_q(u,\Omega)
=\frac12\int_\Omega
A_3^{ij}\,\partial_i u\cdot\partial_j u\,dx\,.
$$
Since $A_3$ is positive definite, its associated Riemannian metric is
\[
g[3]=(\det A_3)A_3^{-1}
=\adj A_3=a(q)^2I_3.
\]
For any vector $\tau\in\gR^3$, we obtain
\[
|\tau|_{g[3]}^2= a(q)^2 |\tau|^2 \,.
\]
In particular,
\[
  E_q(u,\Omega)=\frac{a(q)}2\int_\Omega|Du|^2\,dx\,
   \]
which makes the scope of the extension explicit.

In the case $q=2$, one has $F(y)=|y|$, $g(y)=I_3$, and hence $A_3=I_3$ and $a(2)=1$.

\subsection{The bubbling phenomenon}
When $\N=\Sph^2$, we now discuss the so-called bubbling-off phenomenon.
To this purpose, for $n=2$, equation \eqref{A2} becomes
\begin{equation}
\label{Abubble}
e_F(x,G)=\frac 12\,G^i_\a\,A^{\a\be}_2(x)G^i_\be\,,\quad
A^{\a \be}_2(x)=\frac 1{2\pi} \int_{S^{1}} \frac{(\adj g)_{\a \be}(x,y)}{F(x,y)^2}\,d\s(y)\,,\quad \a,\be=1,2\,.
\end{equation}

We also recall that in the Euclidean case, i.e., when $F(x,y)=|y|$, the minimal energy cost of a bubble is 
(roughly speaking) the infimum of the energy of a map that covers once the target sphere $\Sph^2$ around 
a point $x_0$ of the domain $\O^2$, 
and it is equal to the area $\Ha^2(\Sph^2)$ of the target $2$-sphere.

\vskip0.1cm
{We now give a precise definition of this local energy cost and compute its value in the Finsler case.}

\vskip0.1cm
Let \(\Omega\subset\mathbb R^2\) be an open set, endowed with a Finsler structure $F$.
For every open set $U\subset\Omega$ and every smooth map $u:U\to\mathbb S^2\subset\mathbb R^3$, consider
the energy of $u$ restricted to $U$,
\[
E_F(u,U) =
\frac12\int_U
A_2^{\alpha\beta}(x)\,
\partial_\alpha u(x)\cdot\partial_\beta u(x)\,dx,
\]
where the dot denotes the Euclidean inner product on $\mathbb R^3$ and $A_2=(A^{\a \be}_2)$ is as in \eqref{Abubble}.
Fix $x_0\in\Omega$, $q\in\mathbb S^2$, and 
choose $r_0>0$, such that the closed disk $\overline{B_{r_0}(x_0)} \subset\Omega$.
For $0<r<r_0$, set
\[
\beta_r(x_0)=\inf_{u\in\mathcal A_r}E_F(u,B_r(x_0))\,,
\]
where $\mathcal A_r=
\left\{
u\in C^\infty(\overline{B_r(x_0)},\mathbb S^2) \mid
u=q\text{ near }\partial B_r(x_0),\,\, \deg u=1
\right\}$.
Here $B_r(x_0)$ is equipped with the standard orientation $dx^1\wedge dx^2$, and $\mathbb S^2$ with its outward orientation. 
Moreover,
$\deg u=\frac1{4\pi}\int_{B_r(x_0)}u^*\omega_{\mathbb S^2}$, where $\omega_{\mathbb S^2}$ is the area form of ${\mathbb S^2}$,
normalized by $\int_{\mathbb S^2}\omega_{\mathbb S^2}=4\pi$.
Since $u=q$ near the boundary, this integer equals the topological degree of the map obtained by collapsing $\partial B_r(x_0)$ to a point. 
We can now prove the main result of this section.
\begin{thmx}\label{Tcritexp}
\emph{Under the previous hypotheses, the
limit $\lim_{r\to 0}\beta_r(x_0)$ exists and satisfies
\[
\beta(x_0):=\lim_{r\to 0}\beta_r(x_0)
=\Ha^2(\Sph^2)\sqrt{\det A_2(x_0)}.
\]
The value $\beta(x_0)$ is independent of $q$. Moreover, if $F$ is Riemannian, then $\beta(x_0)=\Ha^2(\Sph^2)$.
}
\end{thmx}

\begin{proof}
Write $A_0=A_2(x_0)$ and the corresponding energy 
\[
E_{0}(u,U)=\frac12\int_U
A^{\alpha\beta}_0\,
\partial_\alpha u\cdot\partial_\beta u\,dx.
\]
First, we establish that, for every admissible radius $r$,
\[
\inf_{u\in\mathcal A_r}E_0(u,B_r(x_0))
=4\pi\sqrt{\det A_0}.
\]
Let $L=A_0^{1/2}$ and make the change of variables
\[
x=x_0+Lz,\qquad v(z)=u(x_0+Lz).
\]
Writing $D_r=L^{-1}(B_r(x_0)-x_0)$, we obtain
\[
E_0(u,B_r(x_0))
=\det L\,\frac12\int_{D_r}|Dv|^2\,dz.
\]
The transformation preserves orientation and degree, and $v=q$ near $\partial D_r$. As a consequence, 
the energy-degree inequality gives
\[
\frac12\int_{D_r}|Dv|^2\,dz
\ge 4\pi|\deg v|=4\pi.
\]
It follows that
\[
E_0(u,B_r(x_0))\ge4\pi\sqrt{\det A_0}.
\]
For the reverse inequality, 
we can consider a smooth map $b:\mathbb R^2\to\mathbb S^2$, obtained by inverting the stereographic projection, 
with orientation chosen so that its degree is $+1$, with energy $4\pi$,
and limit $q$ at infinity. It can be modified to equal $q$ outside a large disk, preserving its degree and 
with energy tending to $4\pi$. Indeed, in a target coordinate chart centered at $q$, its tail has size \(O(|z|^{-1})\) and 
derivative \(O(|z|^{-2})\), so a cutoff on a large annulus introduces an energy error tending to zero. 
By dilation, these maps can be placed inside $D_r$, without changing their two-dimensional Dirichlet energy. 
Transforming back proves the asserted infimum for the energy $E_0$.
Finally, using continuity and positive definiteness, we can find numbers $\varepsilon_r\to 0$, such that
\[
(1-\varepsilon_r)A_0 \le A_2(x)\le (1+\varepsilon_r)A_0 \qquad\text{for }x\in B_r(x_0)\,.
\]
Therefore,
\[
(1-\varepsilon_r)E_0(u,B_r(x_0)) \le E_F(u,B_r(x_0)) \le(1+\varepsilon_r)E_0(u,B_r(x_0))\,.
\]
Taking the infimum yields
\[
(1-\varepsilon_r)4\pi\sqrt{\det A_0}
\le\beta_r(x_0)
\le(1+\varepsilon_r)4\pi\sqrt{\det A_0}\,,
\]
which proves the claim on the limit.
The independence of $q$ follows by applying an orientation-preserving rotation of the target sphere. In the Riemannian case,
\[
A_2=\sqrt{\det\bar g}\,\bar g^{-1},
\qquad \det A_2=1,
\]
and hence $\beta(x_0)=4\pi$.
\end{proof}

Theorem \ref{Tcritexp} says that in the Finsler case the energy cost depends on the choice of the point $x_0$ 
through a factor given by the square root of the determinant of the matrix $A_2(x_0)$ in \eqref{Abubble},
that is equal to one provided that the norm is induced by a scalar product.
It would be desirable to find a relationship between the above factor $\det A_2(x_0)$  and other geometric 
quantities depending on the Minkowski norm $F_{x_0}$.

\end{document}